\documentclass[11pt,a4paper]{article}
\usepackage[margin=1in]{geometry}
\usepackage{amsmath,amssymb,amsthm,graphicx,needspace}
\usepackage{etoolbox,url}

\makeatletter
\patchcmd{\@maketitle}{\begin{tabular}[t]{c}\@author\end{tabular}}
  {{\renewcommand{\and}{ and~}\@author}}{}{}
\ExplSyntaxOn
\seq_new:N \g__wja_names_seq
\seq_new:N \g__wja_short_seq
\tl_new:N  \g__wja_contacts_tl
\bool_new:N \g__wja_new_author_bool

\NewExpandableDocumentCommand{\shortauthors}{}
  { \seq_use:Nnnn \g__wja_short_seq {~and~} {,~} {,~and~} }
\RenewDocumentCommand{\author}{o m}
  {
    \seq_gput_right:Nn \g__wja_names_seq {#2}
    \IfNoValueTF{#1}
      { \seq_gput_right:Nn \g__wja_short_seq {#2} }
      { \tl_if_blank:nF {#1} { \seq_gput_right:Nn \g__wja_short_seq {#1} } }
    \cs_gset:Npn \@author
      { \seq_use:Nnnn \g__wja_names_seq {~and~} {,~} {,~and~} }
    \bool_gset_true:N \g__wja_new_author_bool
  }

\cs_new_protected:Npn \__wja_append:n #1
  {
    \bool_if:NT \g__wja_new_author_bool
      {
        \tl_gput_right:Nn \g__wja_contacts_tl { \par\addvspace{\bigskipamount} }
        \bool_gset_false:N \g__wja_new_author_bool
      }
    \tl_gput_right:Nn \g__wja_contacts_tl {#1}
  }
\NewDocumentCommand{\address}{O{} m}
  {
    \__wja_append:n
      {
        \par\addvspace{\bigskipamount}\noindent
        \tl_if_blank:nF {#1} {(\ignorespaces#1\unskip)~}
        {\upshape\ignorespaces#2\unskip}\par
      }
  }
\NewDocumentCommand{\email}{O{} m}
  {
    \tl_if_blank:nF {#2}
      {
        \__wja_append:n
          {
            \par\nobreak\noindent
            \textit{Email~address}\tl_if_blank:nF {#1} {,~#1}
            \c_colon_str\space
            \cs_if_exist:NTF \href
              { \href{mailto:#2}{\nolinkurl{#2}} }
              { \url{#2} }
            \par
          }
      }
  }

\NewDocumentCommand{\printaddresses}{}
  {
    \tl_if_empty:NF \g__wja_contacts_tl
      {
        \par\group_begin:
        \normalfont\footnotesize\raggedright
        \parskip=0pt\relax \interlinepenalty=10000\relax
        \cs_set_protected:Npn \\ { \unskip ,~\ignorespaces }
        \tl_use:N \g__wja_contacts_tl
        \par\group_end:
        \tl_gclear:N \g__wja_contacts_tl
      }
  }
\AtEndDocument{\printaddresses}
\ExplSyntaxOff
\makeatother

\usepackage{hyperref}
\hypersetup{colorlinks=true,allcolors=blue}

\usepackage{mathtools,booktabs}
\usepackage{graphicx}
\graphicspath{{./}{submit/}}
\usepackage{enumitem}

\numberwithin{equation}{section}

\newtheorem{thm}{Theorem}[section]
\newtheorem{prop}[thm]{Proposition}
\newtheorem{cor}[thm]{Corollary}
\newtheorem{lemma}[thm]{Lemma}
\theoremstyle{remark}

\newcommand{\HFK}{\widehat{\mathit{H\!F\!K}}}
\newcommand{\HFKm}{\mathit{H\!F\!K}^{-}}
\newcommand{\HF}{\widehat{\mathit{H\!F}}}
\newcommand{\CFK}{\mathit{C\!F\!K}^{\infty}}
\newcommand{\CF}{\widehat{\mathit{C\!F}}}

\newcommand{\kk}{\Bbbk}
\newcommand{\bbz}{\mathbb Z}
\newcommand{\calc}{\mathcal{C}}
\newcommand{\calf}{\mathcal{F}}
\newcommand{\bmx}{\mathbf x}
\newcommand{\bmy}{\mathbf y}
\newcommand{\bmalpha}{\boldsymbol\alpha}
\newcommand{\bmbeta}{\boldsymbol\beta}

\newcommand{\ind}[2]{\mathbf 1_{\{#1\in #2\}}}
\newcommand{\bd}{\partial}
\newcommand{\incl}{\hookrightarrow}
\newcommand{\onto}{\twoheadrightarrow}
\newcommand{\dual}{^{\vee}}

\DeclareMathOperator{\rk}{rank}
\DeclareMathOperator{\im}{im}
\DeclareMathOperator{\Sym}{Sym}

\title{On the top and next-to-top terms of knot Floer homology}
\date{}
\author{Jiajun Wang}
\address{LMAM, School of Mathematical Sciences, Peking University, Beijing, 100871, P. R. China}
\email{wjiajun@pku.edu.cn}

\begin{document}

\maketitle

\begin{abstract}
For a nontrivial knot $K$ in the three-sphere, we show that the rank
of the next-to-top term of its knot Floer homology is at least the
rank of the top term. This answers questions of Baldwin and Vela-Vick and of Sivek. We also give
an affirmative answer to the question posed by Hom in \emph{K3}
(Problem~3.55(a)) and by Hom and Park (Question~1.7).
\end{abstract}

\section{Introduction}\label{sec:intro}

For a knot $K\subset S^3$, its knot Floer homology $\HFK(S^3,K)$ \cite{OS24,R1865} detects its Seifert genus $g=g(K)$ as its \emph{top term} $\HFK(S^3,K,g)$ is nonzero \cite[Theorem~1.2]{OS22}.  The top term has rank one if and only if the knot is fibered \cite{G139, N2234}. Ni \cite{N3044} showed that the \emph{next-to-top term} $\HFK(S^3,K,g-1)$  is related to the number of fixed points of the surface monodromy for fibered knots. Baldwin and Vela-Vick asked whether the next-to-top term is nonzero for nontrivial knots. Sivek asked whether its rank is at least the rank in grading $g$ \cite[Questions~1.12 and~1.13]{BV2790}.

Baldwin and Vela-Vick \cite{BV2790} showed that the next-to-top term is nonvanishing for fibered knots. Ni \cite[Theorem~1.1]{N2787} showed the graded inequality when the top term is supported in a single $\bbz/2\bbz$ grading. Binns and Wan \cite{BW3113} established a graded bound for knots with $w$-avoiding exterior. Zhu \cite{Z3111} proved the rank inequality under hypotheses on the torsion order in either of two versions of knot Floer homology. 

In the present paper, we prove the inequality in each Maslov grading. Write $\HFK_m(K,a;\kk)$ for the group in Maslov grading $m$ and Alexander grading $a$ over a field $\kk$.

\begin{thm}\label{thm:main}
Let $K\subset S^3$ be a nontrivial knot  of Seifert genus $g$. For every field $\kk$ and every $m\in\bbz$, we have
\begin{equation}\label{eq:main}
 \dim_{\kk}\HFK_{m-1}(K,g-1;\kk)
 \ \ge\ \dim_{\kk}\HFK_m(K,g;\kk).
\end{equation}
\end{thm}

\begin{cor}\label{cor:ungraded}
Let $K\subset S^3$ be a nontrivial knot  of Seifert genus $g$. For every field $R=\kk$ and $R=\bbz$, we have
$$\rk_R\HFK(K,g-1;R)\ \ge\ \rk_R\HFK(K,g;R),$$
where $\rk_{\bbz}$ denotes free rank.
\end{cor}

For $R=\kk$, Corollary~\ref{cor:ungraded} follows by summing
\eqref{eq:main} over $m$. The case $R=\bbz$ follows from the case
$\kk=\mathbb Q$, since the integral rank equals the dimension
over $\mathbb Q$ after tensoring with $\mathbb Q$.
Since the top term is nonzero, this answers the questions of
Baldwin and Vela-Vick and of Sivek affirmatively.

\vspace{10pt}

In \emph{K3} \cite[Problem~3.55(a)]{K3}, Jennifer Hom asked whether
$\HFKm(K;\mathbb F_2)$ has an $\mathbb F_2$-summand as an
$\mathbb F_2[U]$-module for every nontrivial knot $K\subset S^3$.
Hom and Park \cite[Question~1.7]{HP3115} asked the same question
in their study of ribbon concordance. We give an affirmative answer.

\begin{cor}\label{cor:hom}
Let $K\subset S^3$ be a nontrivial knot of Seifert genus $g$.
Let $m_1(K)$ denote the multiplicity of $\mathbb F_2[U]/(U)$ in
the elementary divisor decomposition of $\HFKm(K;\mathbb F_2)$
over $\mathbb F_2[U]$. Then
$$
 m_1(K)\ge \dim_{\mathbb F_2}\HFK(K,g;\mathbb F_2).
$$
In particular, $m_1(K)\ge 1$.
\end{cor}

As noted in \cite[Remark~(1) following Problem~3.55]{K3}, Hom's
question was answered affirmatively for fibered knots \cite{BV2790}
and, more generally, for knots whose top term is supported in a
single Maslov parity \cite{N2787}.

Hom and Park \cite[following Question~1.7]{HP3115} observed that an
affirmative answer to their question removes the fiberedness
hypothesis from their Theorems~1.3 and~1.6. In particular,
every nontrivial knot admitting a ribbon concordance to a cable
knot of winding number greater than one is prime
(Corollary~\ref{cor:ribbon}).

Theorem~\ref{thm:main} also gives a bound on the number of prime
factors of $K$. In fact, if $K$ has $r$ prime factors, we can
compare the top term with each of the next $r$ terms.

\begin{cor}\label{cor:prime}
Let $K\subset S^3$ be a nontrivial knot of Seifert genus $g$ with
$r$ prime factors, counted with multiplicity. For every field
$\kk$, every $m\in\bbz$ and every integer $0\le j\le r$, we have
$$
 \dim_{\kk}\HFK_{m-j}(K,g-j;\kk)
 \ge \binom{r}{j}\dim_{\kk}\HFK_m(K,g;\kk).
$$
\end{cor}

\begin{cor}\label{cor:gap}
Let $K\subset S^3$ be a nontrivial knot of Seifert genus $g$.
If $\HFK(K,g-j;\kk)=0$ for some field $\kk$ and some integer
$j\ge 1$, then $K$ has at most $j-1$ prime factors, counted with
multiplicity. In particular, if $\HFK(K,g-2;\kk)=0$, then $K$
is prime.
\end{cor}

\begin{proof}
Choose $m$ such that $\HFK_m(K,g;\kk)\ne 0$. If $K$ had at least
$j$ prime factors, Corollary~\ref{cor:prime} would give
$\HFK_{m-j}(K,g-j;\kk)\ne 0$, a contradiction.
\end{proof}

\subsection*{Outline of the proof of Theorem \ref{thm:main}}

Cut the exterior of $K$ along a minimal genus Seifert surface $S$.
Following \cite[Sections~3.3--3.4]{BW3113}, we glue a copy $F$ of
$S$ to the Heegaard surface of a sutured diagram of the resulting
manifold. A generator with $k$ coordinates on $F$ has Alexander
grading $g-k$. Thus the Alexander filtration $\calf$ starts at
$-g$, and $H_*(\calf_{-g})$ is the \emph{bottom term}
$\HFK(S^3,K,-g;\kk)$.

Put $s=m-2g$. By conjugation symmetry \cite[Proposition~3.10]{OS24},
it suffices to prove $\dim T_s\le\dim N_{s+1}$, where
$$T_s=\HFK_s(K,-g;\kk),\qquad N_{s+1}=\HFK_{s+1}(K,1-g;\kk).$$

Let $\calc=\CFK(S^3,K)$, with generators $[\bmx,i,j]$ satisfying
$j-i=A(\bmx)$. Filtering $\calc\{j=0\}$ by $i$ and
$\calc\{i=0\}$ by $j$ gives two spectral sequences from
$\HFK(K;\kk)$ to $\HF(S^3;\kk)$. In each, the part of the differential
lowering the filtration by one induces the \emph{first differential}
$d_1$ on $E^1$. We use the restrictions
$$
 P_s\colon T_s\longrightarrow N_{s+1},\qquad
 Q_{s+1}\colon N_{s+1}\longrightarrow T_s,
$$
where $P_s$ comes from the $i$-filtration and $Q_{s+1}$ from the
$j$-filtration. As in the proof of \cite[Theorem~4.3]{N2787},
we have $Q_{s+1}P_s=0$.
Since $\im P_s\subseteq\ker Q_{s+1}$,
$$
 \rk P_s+\rk Q_{s+1}\le\dim\ker Q_{s+1}+\rk Q_{s+1}=\dim N_{s+1}.
$$
It remains to show that $\rk P_s+\rk Q_{s+1}\ge\dim T_s$.

As in \cite[Section~2.3]{BV2790}, choose $2g$ disjoint arcs
$a_1,\ldots,a_{2g}$ cutting $F$ into a
disk. Each $a_i$ meets its pushoff in a distinguished crossing $c_i$.
The generators containing $c_1,\ldots,c_{2g}$ span a subcomplex
$V\subseteq\calf_{-g}\subseteq\CF(S^3;\kk)$. Since $\calf_{-g}/V$ is acyclic, inclusion
induces $H_s(V)\cong T_s$ (Proposition~\ref{prop:bottom}).
Requiring only $c_2,\ldots,c_{2g}$ gives $V\subseteq W\subseteq\calf_{1-g}$.

Put $a_s=\rk(H_s(V)\to H_s(W))$. If $[x]\in H_s(V)$ dies in $W$,
write $x=\bd y$ with $y\in W$. Since $\bd y\in\calf_{-g}$, the
image $\bar y$ of $y$ in $\calf_{1-g}/\calf_{-g}$ is a cycle.
The connecting homomorphism $Q_{s+1}$ sends $[\bar y]$ to $[x]$.
Thus
$\rk Q_{s+1}\ge\dim T_s-a_s$.

For $(-S^3,K)$ we denote the corresponding groups and maps by primes.
Put $s'=-s-2g$. By Lemma~\ref{lem:prime},
$T'_{s'}$ and $Q'_{s'+1}$ are dual to $T_s$ and $P_s$, respectively.
The same argument gives $\rk P_s\ge\dim T_s-a'_{s'}$. Adding the
two bounds, we see that it suffices to prove $a_s+a'_{s'}\le\dim T_s$.

In \cite{BV2790,BW3113,Z3111}, reversing the ambient orientation reduces
one case to another. We compare the inclusion ranks for both orientations
simultaneously. Our argument has two new ingredients.

\emph{First}, we realize $V\subseteq W$ and $V'\subseteq W'$ on a
common singly pointed Heegaard diagram, preserving both inclusion
ranks. We arrange that the distinguished crossings $c_i$ for $(S^3,K)$
and $d_i$ for $(-S^3,K)$ bound an elementary bigon $B_i$. Write
$I\colon V_c\incl W_c$ for the first inclusion. By duality
\cite{OS13,H2051}, the second is dual to a projection
$L\colon W_d\onto V_d$.

\emph{Second}, we use the bigons to construct a chain isomorphism
$D\colon V_d\to V_c$ of degree $-2g$. Let $A_i$ count disks weighted
by their multiplicities in $B_i$. Each disk counted by $A_i$ replaces
$d_i$ by $c_i$. No disk in the differential can introduce $d_i$ or
remove $c_i$. Thus $A_1\cdots A_{2g}$ induces a map $W_d\to W_c$
as the following composition
$$
 W_d\xrightarrow{\ L\ }V_d\xrightarrow[\cong]{\ D\ }V_c
       \xrightarrow{\ I\ }W_c.
$$
To see that $D$ is an isomorphism, we filter by the total multiplicity
outside the bigons. Only the sequence of elementary bigons
$B_{2g},\ldots,B_1$ preserves the filtration level. Thus the matrix
of $D$ is triangular with diagonal entries $\pm1$.

We apply $A_1$ last because $A_2\cdots A_{2g}$ already induces
a map $\overline B\colon W_d\to W_c$. We show that
$A_1=R_1\bd-\bd R_1$ for some diagonal operator $R_1$.
Since $R_1$ sends each generator to a scalar multiple of itself,
it preserves $W_c$. Thus $-R_1\overline B$ gives a nullhomotopy
of $IDL$ with values in $W_c$ (Proposition~\ref{prop:factor}).

Thus $D_*$ embeds $\im H_{s+2g}(L)$ in $\ker H_s(I)$. Since duality
reverses the Maslov grading, this gives $a'_{s'}\le\dim T_s-a_s$,
as desired.

\vspace{10pt}

The paper is organized as follows. We construct the diagram in
Section~\ref{sec:page}. In Section~\ref{sec:arrows} we compute the
gradings and use the first differentials to reduce Theorem~\ref{thm:main}
to a comparison of inclusion ranks. We construct $V$ and $W$ in
Section~\ref{sec:bottom}, realize both inclusions on one diagram in
Section~\ref{sec:common}, and prove Theorem~\ref{thm:main} and
Corollaries~\ref{cor:hom}, \ref{cor:prime} and~\ref{cor:ribbon}
in Section~\ref{sec:weights}.

\subsection*{AI declaration}
The author used Codex to improve ideas, make figures, and check the grammar. The author takes full responsibility for the manuscript.

\subsubsection*{Acknowledgement}

The author thanks Kai Zhu for sharing his work on a seminar talk at Peking University. The author is partially supported by the National Key R\&D Program of China 2025YFA1017500 and NSFC grant 12131009.

\section{A Heegaard diagram of the knot}\label{sec:page}

Let $K\subset S^3$ be a nontrivial knot and let $S$ be a Seifert surface of $K$ of minimal genus $g$. Following Binns and Wan \cite[Sections~3]{BW3113}, we construct a doubly pointed Heegaard diagram for $(S^3,K)$. For fibered knots, see Baldwin and Vela-Vick \cite[Sections~2]{BV2790}. 

\subsection{The complement of the Seifert surface}

Cutting the exterior $S^3\setminus\nu(K)$ of $K$ along $S$
gives a sutured manifold $M_S$. Write
$$
\bd M_S=S_-\cup A\cup S_+,
$$
where $S_-$ and $S_+$ are two copies of $S$ and $A$ is the
annulus obtained by cutting the torus $\bd\nu(K)$ along the
longitude $S\cap\bd\nu(K)$. We keep the identifications of
$S_-$ and $S_+$ with $S$ and choose a product structure
$A=\bd S\times[-1,1]$ such that
$\bd S_\pm=\bd S\times\{\pm1\}$ and the interval direction
is meridional.

Following Juh\'asz \cite[Propositions~2.13--2.14]{J1247},
choose a balanced sutured Heegaard diagram of $M_S$.
Let $C$ denote its Heegaard surface. Since $M_S$ has one
suture, $C$ is connected and has one boundary component.
We may assume that $\bd C=\bd S\times\{0\}$.
We call the attaching circles of this sutured Heegaard
diagram the \emph{exterior circles}.

Compressing $C$ along the exterior $\alpha$ circles gives
a surface isotopic to $S_-\cup(\bd S\times[-1,0])$.
Similarly, compressing $C$ along the exterior $\beta$ circles
gives a surface isotopic to $S_+\cup(\bd S\times[0,1])$.
Both surfaces are homeomorphic to $S$.

Let $g+k$ denote the genus of $C$. Since compressing $C$
along either set of exterior circles reduces its genus to $g$,
there are exactly $k$ exterior $\alpha$ circles and $k$
exterior $\beta$ circles.

\subsection{The attaching circles}

Let $F$ be a copy of $S$. Gluing $F$ to $C$ by an
orientation-reversing identification of their boundaries gives
a closed surface
$$
\Sigma=C\cup_{\bd C=\bd F}F
$$
of genus $2g+k$. We call $F$ the \emph{page} and $\bd F$ the
\emph{seam}. Since there are $k$ exterior circles in each set,
we need $2g$ additional $\alpha$ circles and $2g$ additional
$\beta$ circles to obtain a Heegaard diagram on $\Sigma$.
We call these additional attaching circles the \emph{page circles}.

\begin{figure}[!ht]
\centering
\includegraphics[width=.8\linewidth]{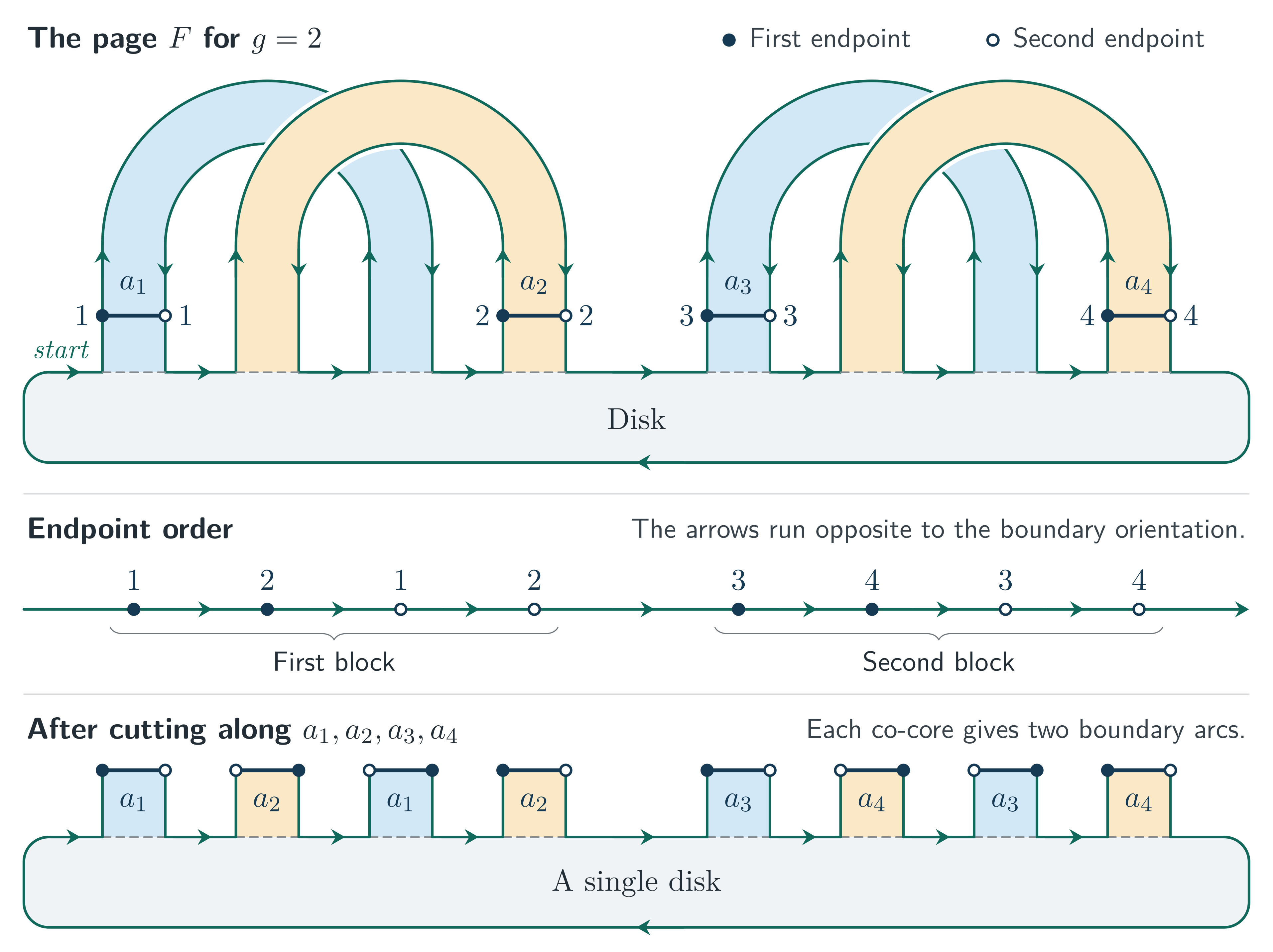}
\caption{The co-cores of two interleaved pairs of bands.
Following the arrows along $\bd F$ gives the two blocks
$1\,2\,1\,2\mid 3\,4\,3\,4$ in \eqref{eq:word}. Cutting along
the four co-cores gives a disk.}\label{fig:bands}
\end{figure}

Let $r=2g$. Choose $r$ disjoint properly embedded arcs
$a_1,\ldots,a_r$ cutting $F$ into a disk. We may assume that
their endpoints occur along $\bd F$, opposite to its boundary
orientation, in the order
\begin{equation}\label{eq:word}
  1\,2\,1\,2\ \mid\ 3\,4\,3\,4\ \mid\ \cdots\
  \mid\ (r-1)\,r\,(r-1)\,r.
\end{equation}
Here the two occurrences of $i$ denote the two endpoints of
$a_i$. Such a collection of arcs can be obtained by presenting
$F$ as a disk with $g$ interleaved pairs of bands and taking
the co-cores of the bands. We call the four consecutive endpoints
of $a_{2j-1}$ and $a_{2j}$ the $j$th \emph{block}, for
$1\le j\le g$. Figure~\ref{fig:bands} illustrates this
construction for $g=2$.

\begin{figure}[!ht]
\centering
\includegraphics[width=.8\linewidth]{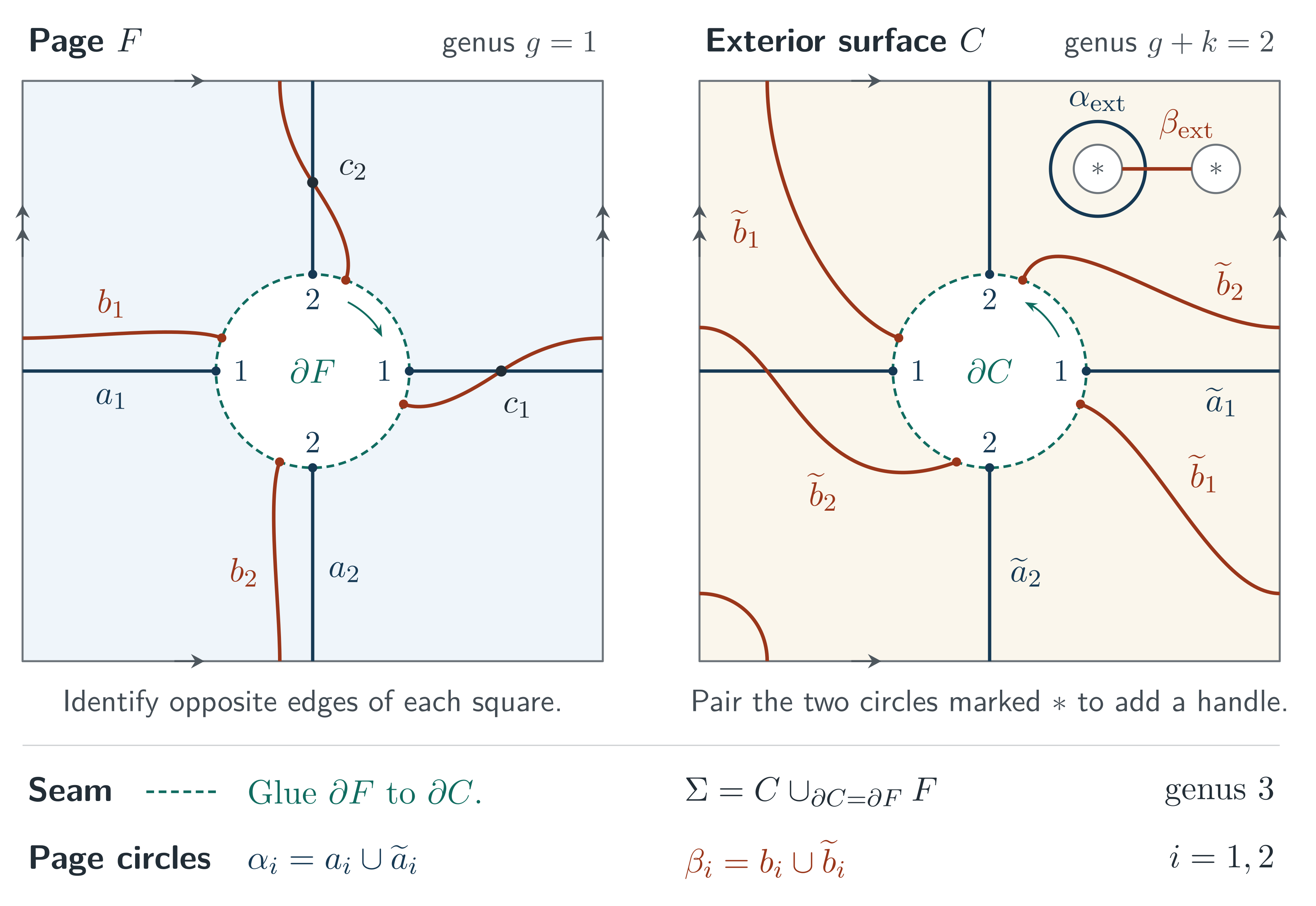}
\caption{The arcs on $F$ and their lifts on $C$ for $g=k=1$.
The arrows on the dashed circles give the boundary orientations.}
\label{fig:attaching}
\end{figure}

For each $i$, let $b_i$ be a small pushoff of $a_i$ obtained
by moving both endpoints of $a_i$ in the positive direction
of $\bd F$, so that $a_i$ and $b_i$ intersect transversely
in a single point $c_i$. We choose a narrow strip about each
$a_i$ containing $b_i$ such that these strips are pairwise
disjoint and their complement in $F$ is a disk.
The left half of Figure~\ref{fig:attaching} shows the arcs
$a_i$ and $b_i$ when $g=1$.

We now extend $a_i$ and $b_i$ to page circles $\alpha_i$
and $\beta_i$ on $\Sigma$, respectively. Compressing $C$
along the exterior $\alpha$ circles gives a surface which
we identify with $S$. On this copy of $S$, we may isotope
the arcs $a_1,\ldots,a_r$, relative to a collar of the
boundary, so that they are disjoint from the scars of the
compressing disks. Indeed, we may first shrink the scars
and move them off the arcs by an ambient isotopy, and then
apply the inverse isotopy to the arcs.

\begin{figure}[!ht]
\centering
\includegraphics[width=\linewidth]{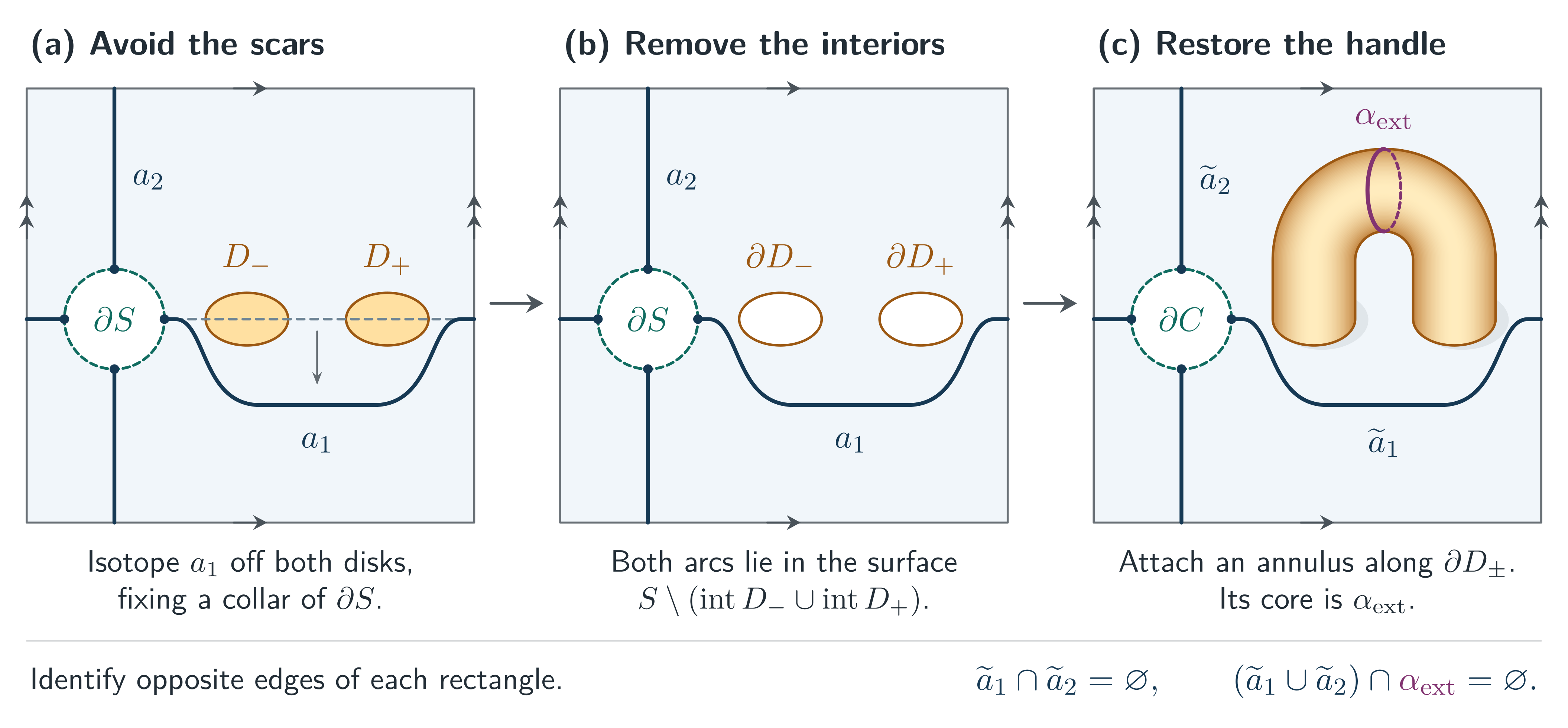}
\caption{Lifting the arcs from $S$ to $C$. Once the arcs miss
the two disk scars $D_-$ and $D_+$, they remain unchanged
when we replace the disks by an annulus. Thus the lifts miss
its core $\alpha_{\mathrm{ext}}$.}\label{fig:lifting}
\end{figure}

The resulting arcs lift to disjoint arcs on $C$ missing
the exterior $\alpha$ circles. Joining the lift of $a_i$
to $a_i\subset F$ gives the page $\alpha$ circle $\alpha_i$.
Figure~\ref{fig:lifting} illustrates the lift for $g=k=1$.

Similarly, compressing $C$ along the exterior $\beta$ circles,
we extend $b_i$ to the page $\beta$ circle $\beta_i$.
We may first lift the $a_i$ on both sides and then adjust
the endpoints on the $\beta$ side in disjoint intervals of
$\bd C$. A page $\alpha$ circle may intersect exterior
$\beta$ circles, and vice versa.

\begin{figure}[!ht]
\centering
\includegraphics[width=.8\linewidth]{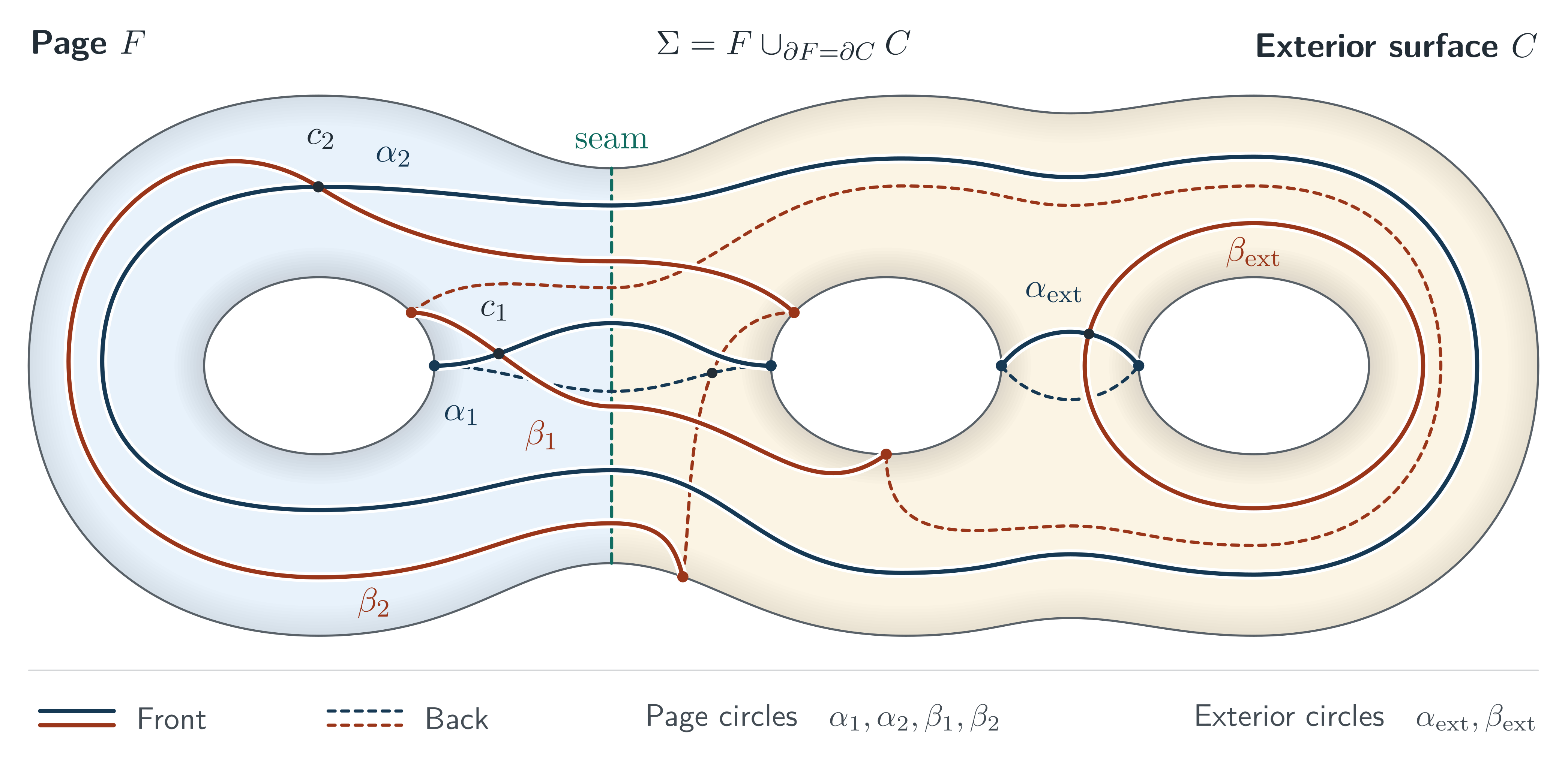}
\caption{The genus-three surface $\Sigma$ after gluing. Each
page circle crosses the seam twice. The exterior circles lie
in $C$. Black dots mark intersections.}\label{fig:sigma}
\end{figure}

In Figure~\ref{fig:attaching}, we glue $\bd F$ to $\bd C$ by
matching endpoints in corresponding positions. For example,
identifying the endpoints marked $1$ gives the page circle
$\alpha_1=a_1\cup\widetilde a_1$ in Figure~\ref{fig:sigma}.

\begin{lemma}\label{lem:closed}
The exterior circles and the page circles give a Heegaard
diagram of $S^3$ in which the seam represents $K$.
With the orientation of $\Sigma$ fixed, the two choices
of which compressed face carries the $a_i$ give opposite
ambient orientations in the order $(\bmbeta,\bmalpha)$.
\end{lemma}

\begin{proof}
Write a regular neighborhood of $S$ in $S^3$ as
$F\times[-1,1]$ with $\{x\}\times[-1,1]$ collapsed to a
point for each $x\in\bd F$. Then $F\times\{0\}$ is a copy
of $S$ with boundary $K$.

To identify the complement of this neighborhood with $M_S$
up to collars, consider a meridian disk of $K$. The disk
meets $S$ in a radius and the neighborhood of $S$ in a
sector about this radius. The complementary sector extends
the annulus $A$ to the center of the disk, and its two sides
extend the two copies of $S$. Here we use the meridional
product structure on $A$.

The union of $C$ and $F\times\{0\}$ is $\Sigma$.
On either side of $\Sigma$, cutting along the compressing
disks bounded by the exterior circles gives a thickening
of $F$. The page circles become the doubles of the $a_i$
on one side and of the $b_i$ on the other. They bound
product disks in the corresponding thickenings of $F$.
Since each collection of arcs cuts $F$ into a disk, the
corresponding product disks cut the thickening into a ball.
Thus both sides of $\Sigma$ are handlebodies.

Keeping the orientation of $\Sigma$ fixed and interchanging
the two handlebodies reverses the orientation of $S^3$.
Since the $b_i$ are pushoffs of the $a_i$, the same
description of the product disks applies after interchanging
the two sides.
\end{proof}

We choose the first diagram to represent $(S^3,K)$.
If necessary, we stabilize the sutured Heegaard diagram in
a disk disjoint from the lifts of the arcs so that the genus
of $\Sigma$ is at least three. We use the same stabilization
for both ambient orientations.

\subsection{The basepoints}\label{subsec:sweep}

By Lemma~\ref{lem:closed}, the seam represents $K$. After the sweep
described below, we choose $w,z\in\bd F$ as in
\cite[Definition~3.7]{OS46} so that one
of the two arcs of $\bd F$ between them misses the $\alpha$ circles
and the other misses the $\beta$ circles. Pushing the interiors of
the two arcs into the corresponding handlebodies gives $K$.

\begin{figure}[htbp]
\centering
\includegraphics[width=270.82bp]{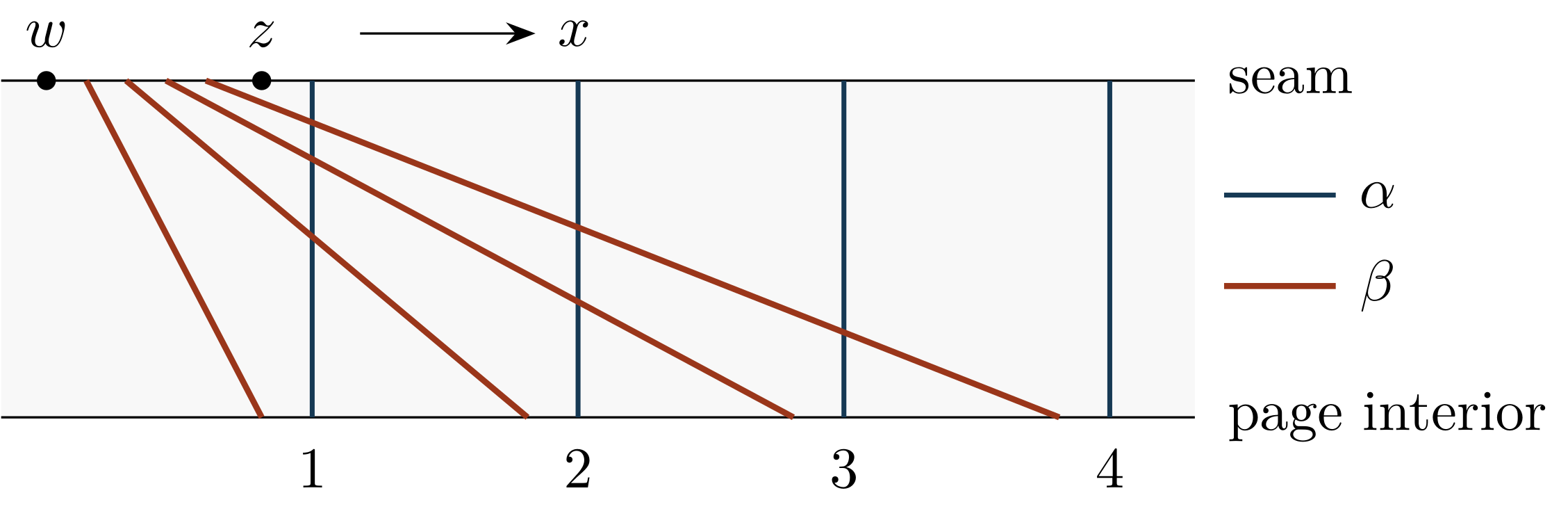}
\caption{The sweep for a page of genus one. The labels number the
four endpoints of the two arcs, in order. The fourth $\beta$ leg
crosses three $\alpha$ legs before reaching the seam. The return
on $C$ is omitted.}\label{fig:collar}
\end{figure}

We isotope the $\beta$ circles in a collar of $\bd F$ so that all
the endpoints of the $b_i$ lie between two consecutive endpoints
of the $a_i$. We call this isotopy the \emph{sweep}
(Figure~\ref{fig:collar}).

Number the $4g$ endpoints of the $a_i$ consecutively in the order
\eqref{eq:word}. We call the strand of an $\alpha$ circle at the
$i$th endpoint the $i$th $\alpha$ \emph{leg}, and the corresponding
strand of its pushoff the $i$th $\beta$ \emph{leg}. For example,
the first and third $\alpha$ legs both belong to $a_1$.

On the $F$ side of the collar, take coordinates
$(x,t)\in\mathbb R/(4g+1)\bbz\times[0,1]$, where $t$ increases
towards the seam and $x$ increases in the order of the endpoints.
Thus $dx\wedge dt$ is positive. Let the $i$th $\alpha$ leg be
$x=i$. Choose
$$
 0<\epsilon<\tfrac14,\qquad
 0<\rho_1<\cdots<\rho_{4g}<1-\epsilon.
$$
Before the sweep the $j$th $\beta$ leg is given by $x=j-\epsilon$.
On the $F$ side of the collar we isotope it to the graph
\begin{equation}\label{eq:sweep}
             x_j(t)=(1-t)(j-\epsilon)+t\rho_j .
\end{equation}
On the $C$ side we reverse this motion so that the leg returns
to $x=j-\epsilon$ before it meets an old circle or joins the lift
on $C$. Smooth the curves near the ends of the two collars.
Since $0<x_1(t)<\cdots<x_{4g}(t)$ for all $t$, the $\beta$ legs
remain disjoint and the isotopy misses $x=0$. On $F$ the $j$th
$\beta$ leg runs from $x=j-\epsilon$ to $x=\rho_j<1$. It therefore
crosses exactly the $\alpha$ legs with $i<j$, in decreasing order of $i$.

Place $w$ at $x=0$ on the seam and $z$ at a point with
$\rho_{4g}<x<1$. The arc of increasing $x$ from $w$ to $z$
contains every $\beta$ endpoint and no $\alpha$ endpoint.
Its complementary arc misses all the $\beta$ circles. Thus these
basepoints give a doubly pointed Heegaard diagram of $(S^3,K)$.

Finally, move $w$ along $x=0$ into the interior of the disk obtained
by cutting $F$ along the strips. This path lies in a single
complementary region. We use the same orientation of $F$ and the
same direction along $\bd F$ for both ambient orientations.

\section{Gradings and differentials}\label{sec:arrows}

We first compute the Alexander grading on the diagram of
Section~\ref{sec:page}. We then use the first differentials of
two spectral sequences to compare the bottom two terms of knot
Floer homology. Throughout this section, $\kk$ is a field.

\subsection{The Alexander and Maslov gradings}

Let $(\Sigma,\bmbeta,\bmalpha,w,z)$ be the doubly pointed
Heegaard diagram of $(S^3,K)$ constructed in
Section~\ref{sec:page}, where $\Sigma=C\cup_{\bd C=\bd F}F$.
We fix a coherent system of orientations as in
\cite[Definition~3.11]{OS17} and define the Floer complexes
over $\bbz$ using signed counts of holomorphic disks.
We then take coefficients in $\kk$ by tensoring over $\bbz$. 

Keep the order $(\bmbeta,\bmalpha)$ and interchange $w$ and $z$, we get $S^3$ with orientation preserved and $K$ with orientation reversed. Thus $(\Sigma,\bmbeta,\bmalpha,z,w)$ is a doubly pointed Heegaard diagram for $(S^3,-K)$, where $-K$ denotes $K$ with the opposite orientation. 
Let $A_{w,z}$
and $A_{z,w}$ be the respective Alexander gradings, normalized
by symmetry about zero. Let $M_w$ denote the Maslov grading of the pointed diagram
$(\Sigma,\bmbeta,\bmalpha,w)$ of $S^3$,
and $M_z$ denote the Maslov grading of the pointed diagram
$(\Sigma,\bmbeta,\bmalpha,z)$ of $S^3$.
The two diagrams have the same generators.
We normalize both Maslov gradings so that the generator of
$\HF(S^3;\kk)$ has grading zero.

For a Whitney disk $\phi\in\pi_2(\bmx,\bmy)$, we have
\begin{align}
 A_{w,z}(\bmx)-A_{w,z}(\bmy)&=n_z(\phi)-n_w(\phi),\label{eq:Alexander}\\
 M_w(\bmx)-M_w(\bmy)&=\mu(\phi)-2n_w(\phi),\label{eq:Maslov}\\
 M_z(\bmx)-M_z(\bmy)&=\mu(\phi)-2n_z(\phi).\label{eq:Maslov-z}
\end{align}
Since the order $(\bmbeta,\bmalpha)$ is fixed, $\phi$ still runs from $\bmx$ to $\bmy$ after we interchange $w$ and $z$.  Thus $A_{z,w}(\bmx)+A_{w,z}(\bmx)=A_{z,w}(\bmy)+A_{w,z}(\bmy)$. By the normalization of the Alexander gradings, we have $A_{z,w}=-A_{w,z}$. Write $A=A_{w,z}$ for the Alexander grading of $(S^3,K)$.

It follows from \eqref{eq:Alexander}--\eqref{eq:Maslov-z} that
$M_z=M_w-2A$ up to an additive constant. 
To determine the constant,
consider a generator $[\bmx,i,j]$ of $\CFK(S^3,K)$, where
$j-i=A(\bmx)$. The projections to $\mathit{CF}^{\infty}(S^3)$
based at $w$ and $z$ send this generator to $[\bmx,i]$ and
$[\bmx,j]$, respectively. Both projections induce the same
absolute Maslov grading \cite[proof of Proposition~3.8]{OS24}.
Thus
$$
 M_w(\bmx)+2i=M_z(\bmx)+2j,
$$
which gives $M_z=M_w-2A$.

For a domain from $\bmx$ to $\bmy$, the part of its boundary on
the first set of attaching circles runs from $\bmx$ to $\bmy$.
For the order $(\bmbeta,\bmalpha)$ this is the $\beta$ part.
In Lemma~\ref{lem:prime} we interchange both the attaching systems
and the basepoints to pass from $(S^3,K)$ to $(-S^3,K)$.
The two sign changes then cancel, so the Alexander grading is
preserved.

\subsection{The Alexander grading on the diagram}
We now return to the diagram of Section~\ref{sec:page}. The
following calculation is similar to \cite[Lemma~2.1]{BV2790}.
We include the proof to specify the sign for the order
$(\bmbeta,\bmalpha)$.

\begin{lemma}\label{lem:occupancy}
For any generator $\bmx$ of the marked diagram, let $f(\bmx)$ be
the number of its coordinates on the page. Then
\begin{equation}\label{eq:page}
                         A(\bmx)=g-f(\bmx).
\end{equation}
\end{lemma}
\begin{proof}
Let $\phi$ be a Whitney disk from $\bmx$ to $\bmy$. We compute
$n_z(\phi)-n_w(\phi)$ by following the path from $w$ to $z$
described in Section~\ref{subsec:sweep}. It crosses only $\beta$ legs. Since $dx\wedge dt$
is positive, the multiplicity drops by one at each outward crossing
of coefficient one and increases by one at each inward crossing.

The $\beta$ part of the boundary runs from $\bmx$ to $\bmy$.
An arc from $F$ to $C$ contributes $1$ to the algebraic number
of outward crossings, and an arc from $C$ to $F$ contributes $-1$.
A closed curve or an arc with both ends on the same side contributes
zero. Thus the algebraic count is $f(\bmx)-f(\bmy)$, and
\eqref{eq:Alexander} gives
$$
 A(\bmx)-A(\bmy)=n_z(\phi)-n_w(\phi)=f(\bmy)-f(\bmx).
$$
All generators represent the same $\mathrm{Spin}^c$ structure.
It follows that $A(\bmx)+f(\bmx)$ is a constant, say $k$.

Since only the $2g$ new circles of each set meet $F$, we have
$0\le f(\bmx)\le 2g$. Thus all Alexander gradings lie in $[k-2g,k]$.
By genus detection \cite[Theorem~1.2]{OS22} and conjugation symmetry
\cite[Proposition~3.10]{OS24}, both $-g$ and $g$ occur. Hence $k=g$.
Here we may use integral coefficients since the Alexander grading
of a generator is independent of the coefficients.
\end{proof}

\subsection{The two first differentials}
For $s\in\bbz$, put
$$
 T_s=\HFK_s(K,-g;\kk),\qquad N_{s+1}=\HFK_{s+1}(K,1-g;\kk).
$$
By the conjugation symmetry \cite[Proposition~3.10]{OS24}, it suffices
to prove $\dim T_s\le\dim N_{s+1}$ for every $s$. We define two
maps between these groups using the same diagram of $(S^3,K)$.

Let $\calc=\CFK(S^3,K)$. The generators are triples $[\bmx,i,j]$
with $i,j\in\bbz$ and $j-i=A(\bmx)$, and the differential is
$$
 \bd[\bmx,i,j]=
 \sum_{\bmy}\ \sum_{\substack{\phi\in\pi_2(\bmx,\bmy)\\ \mu(\phi)=1}}
 \#\widehat{\mathcal M}(\phi)
 [\bmy,i-n_w(\phi),j-n_z(\phi)],
$$
where $\pi_2(\bmx,\bmy)$ denotes the set of homotopy classes of
Whitney disks from $\bmx$ to $\bmy$, and $\#\widehat{\mathcal M}(\phi)$
is the signed count of holomorphic representatives modulo translation.
By positivity of intersections, the multiplicities $n_w(\phi)$
and $n_z(\phi)$ at the two basepoints are nonnegative. Thus the
differential never increases either filtration index.

For $a,b\ge 0$, denote
$$
 d_{ab}\bmx=
 \sum_{\bmy}\ \sum_{\substack{\phi\in\pi_2(\bmx,\bmy),\  \mu(\phi)=1\\ n_w(\phi)=a,\ n_z(\phi)=b}}
 \#\widehat{\mathcal M}(\phi)\,\bmy.
$$
Grouping the disks by their multiplicities, we obtain
$$
 \bd[\bmx,i,j]=\sum_{a,b\ge 0}[d_{ab}\bmx,i-a,j-b].
$$

On the slice $\calc\{i=0\}$ only disks with $n_w=0$
contribute to the differential. This is the hat complex with
basepoint $w$, filtered by $j=A(\bmx)$. Thus
$$
 \bd_w=\sum_{b\ge 0}d_{0b},\qquad
 \calf_k=\langle\bmx\mid A(\bmx)\le k\rangle .
$$
Similarly, $\calc\{j=0\}$ is the hat complex with basepoint $z$,
filtered by $i=-A(\bmx)$, with differential
$\bd_z=\sum_{a\ge 0}d_{a0}$.

Both filtrations are defined on the same diagram of $(S^3,K)$.
Each gives a spectral sequence converging to $\HF(S^3;\kk)$
\cite[Lemma~3.6]{OS24}. In either case $d_{00}$ preserves the
filtration level and $E^1=H(d_{00})=\HFK(K;\kk)$.

The \emph{first differential} $d_1$ on $E^1$ is induced by the
part of the differential lowering the filtration by one. On
$\calc\{j=0\}$ this is $d_{10}$, which lowers $i$ by one. On
$\calc\{i=0\}$ it is $d_{01}$, which lowers $j$ by one.
By abuse of notation, we also use $d_{10}$ and $d_{01}$ for
their induced homomorphisms on homology. Denote their restriction on $T_s$ and $N_{s+1}$ by
\begin{equation}\label{eq:maps}
 P_s=d_{10}\colon T_s\longrightarrow N_{s+1},\qquad
 Q_{s+1}=d_{01}\colon N_{s+1}\longrightarrow T_s.
\end{equation}
By \eqref{eq:Alexander} and \eqref{eq:Maslov}, $d_{10}$ raises
both $A$ and $M_w$ by one, whereas $d_{01}$ lowers both by one.

Ni \cite[Section 4]{N2787} uses
the following argument in Alexander gradings $g$ and $g-1$. We give
it in gradings $-g$ and $1-g$.

\begin{lemma}\label{lem:upper}
We have $Q_{s+1}P_s=0$ and hence $\rk P_s+\rk Q_{s+1}\le\dim N_{s+1}$.
\end{lemma}
\begin{proof}
The terms of $\bd^2=0$ with $(n_w,n_z)=(0,0)$ give $d_{00}^2=0$.
Those with $(n_w,n_z)=(1,0)$ or $(0,1)$ show that $d_{10}$ and
$d_{01}$ anticommute with $d_{00}$, so both induce maps on
$H(d_{00})$. The terms with $(n_w,n_z)=(1,1)$ give
$$
 d_{01}d_{10}+d_{10}d_{01}+d_{00}d_{11}+d_{11}d_{00}=0.
$$
Passing to $H(d_{00})$, we obtain
$$
 d_{01}d_{10}+d_{10}d_{01}=0.
$$
On $T_s$, the second summand factors through Alexander grading
$-g-1$, where knot Floer homology vanishes. Thus
$Q_{s+1}P_s=d_{01}d_{10}=0$ on $T_s$. Since
$\im P_s\subseteq\ker Q_{s+1}$, rank--nullity for $Q_{s+1}$
gives the inequality.
\end{proof}

\subsection{Reversing the ambient orientation}\label{subsec:marked}
To compute the rank of $P_s$ for $(S^3,K)$, we consider the
analogue of $Q_{s+1}$ for $(-S^3,K)$ in a different Maslov degree.
A reflection gives an orientation-preserving
diffeomorphism of pairs
$$  (-S^3,K)\cong(S^3,\overline K), $$
where $\overline K$ is the mirror of $K$ with the induced orientation.
We keep the notation $(S^3,K)$ and $(-S^3,K)$ throughout, since we
reverse the ambient orientation and keep the orientation of $K$.

Baldwin and Vela-Vick \cite[Remarks~2.4 and~2.5]{BV2790} use orientation
reversal to replace a nonidentity monodromy by its inverse if
necessary, so that the monodromy is not right-veering. Similarly,
when $\alpha_1$ and $\beta_1$ are not isotopic, Binns and Wan
\cite[proof of Theorem~5.8]{BW3113} use this symmetry to assume that
$\beta_1$ lies to the left of $\alpha_1$ in their diagram.
Zhu \cite{Z3111} passes to the mirror knot
when the free tower of the minus theory starts in Alexander
grading $g$, and then uses mirror duality and conjugation symmetry to
transfer the graded inequality back to $K$.

We use Zhu's change of gradings $(M,A)\mapsto(2A-M,A)$ to compare
the maps in the two orientations. More precisely, $P_s$ for
$(S^3,K)$ is the transpose of $Q'_{1-s-2g}$ for $(-S^3,K)$
(Lemma~\ref{lem:prime}).

We will need the freedom to compute the two ranks on different
diagrams. We explain how to keep track of both basepoint
multiplicities in the signed invariance theorem
\cite[Theorem~3.1]{OS24}. By \cite[Proposition~3.9]{OS46}, moves
away from $w$ and $z$ relate our diagram to one with a distinguished
meridian. For isotopies, stabilizations and changes of almost complex
structure, we record both multiplicities in the signed maps of
\cite[Section~3]{OS24}. For a handleslide, we first arrange that
$w$ and $z$ lie in the same region of the auxiliary diagram.

Cut the Heegaard surface along the complete attaching system being
changed. The resulting surface is connected, and the band core joins
distinct boundary components. Cutting along the core therefore leaves
the surface connected. Join $w$ to $z$ by a path missing both the
system and the core. Choose the band and the small translates of
\cite[Section~9]{OS17} in a thin neighborhood disjoint from this path.
This choice uses the freedom to move the meridian away from the
marks in intermediate diagrams \cite[Section~3]{OS24}.

It follows that $n_w=n_z$ on every auxiliary domain. Thus the two
admissibility conditions agree and we may use the same signed top
class in the diagonal summand. The triangle map with this class
shifts the filtration indices by $(-n_w,-n_z)$
\cite[Section~3.2]{OS24}. The small triangles miss both marks.
Recording the same multiplicities in the polygon homotopies gives
a filtered equivalence. In particular, the graded ranks of both
first differentials are independent of the diagram.

We next interchange $\bmbeta$ and $\bmalpha$, keeping the oriented
surface and the retained basepoint fixed. This replaces the pointed
complex $C$ by its dual $C\dual$, where $(C\dual)_j=(C_{-j})^*$
and the differential is the transpose of that on $C$. Indeed,
rotating the strip $\mathbb R\times[0,1]$ by
$(u,t)\mapsto(-u,1-t)$ and reversing the path of complex structures
gives a disk from $\bmy$ to $\bmx$ with the same domain.
For the signed pairing see
\cite[Lemma~5.1]{OS35} together with the conjugation and reversal
identifications in \cite[Section~2.2]{OS18}. The absolute grading is
negated by the normalization on $S^3$. On these diagrams different
coherent choices change the basis by signs, since the normalized
periodic group is zero \cite[Lemma~4.16]{OS17}. Such signs preserve
every span of tuples used below.

\begin{lemma}\label{lem:prime}
Let $T'_s,N'_{s+1},P'_s$ and $Q'_{s+1}$ denote the analogues of $T_s,N_{s+1},P_s$ and $Q_{s+1}$, respectively, for $(-S^3,K)$. If $r=2g$ and $s'=-s-r$, then
$$ \dim T'_{s'}=\dim T_s,\qquad \rk Q'_{s'+1}=\rk P_s.$$
\end{lemma}

\begin{proof}
Fix the orientation of $\Sigma$. With our conventions we have
$$
\begin{aligned}
 (\Sigma,\bmbeta,\bmalpha,w,z)&\quad\longleftrightarrow\quad (S^3,K),\\
 (\Sigma,\bmalpha,\bmbeta,z,w)&\quad\longleftrightarrow\quad (-S^3,K).
\end{aligned}
$$
Indeed, interchanging the two sets of attaching circles reverses
the ambient orientation. It also reverses the orientation of $K$,
since both arcs describing $K$ are traversed in the opposite
direction. Interchanging $w$ and $z$ restores the orientation of $K$.

For the corresponding generators we have
$$
 A'=A,\qquad M'=-M_z=-M_w+2A .
$$
Indeed, reversing a disk and interchanging its two multiplicities
preserves the Alexander difference, and the absolute shift is fixed
by symmetry. The new $w$-based slice is the dual of the original
$z$-based slice. A disk with $(n_w,n_z)=(1,0)$ in the original
diagram gives a disk in the opposite direction with
$(n_{w'},n_{z'})=(0,1)$, where $w'=z$ and $z'=w$. Thus on the
$E^1$ page, the first differential $d'_{01}$ is the transpose
of $d_{10}$ over $\kk$. The table records the degrees at the
two ends of $P_s$.
\begin{center}
\begin{tabular}{@{}lccc@{}}
\toprule
 & Original $(M_w,A)$ & $M_z=M_w-2A$ & Dual $(M',A')$\\
\midrule
Source of $P_s$ & $(s,-g)$ & $s+2g$ & $(s',-g)$\\
Target of $P_s$ & $(s+1,1-g)$ & $s+2g-1$ & $(s'+1,1-g)$\\
\bottomrule
\end{tabular}
\end{center}
Reading the last column from bottom to top, we see that the transpose
of $P_s$ is $Q'_{s'+1}\colon N'_{s'+1}\to T'_{s'}$. This proves
both equalities. By filtered invariance we can compute the rank of
$Q'_{s'+1}$ on any doubly pointed diagram of $(-S^3,K)$.
\end{proof}

\subsection{The inclusion maps}
Put $r=2g$ and $s'=-s-r$. We now express the rank of $Q_{s+1}$
in terms of the first two levels of the Alexander filtration.
By Lemma~\ref{lem:occupancy}, the lowest Alexander grading of a
generator in the diagram of Section~\ref{sec:page} is $-g$.
Hence $H_s(\calf_{-g})=T_s$ and
$H_{s+1}(\calf_{1-g}/\calf_{-g})=N_{s+1}$. Consider the short
exact sequence
$$
 0\longrightarrow \calf_{-g}\longrightarrow \calf_{1-g}
 \longrightarrow \calf_{1-g}/\calf_{-g}\longrightarrow 0.
$$
The connecting homomorphism $N_{s+1}\to T_s$ is precisely $Q_{s+1}$.
Indeed, for a representative $u_1$ in Alexander grading $1-g$ with
$d_{00}u_1=0$, we have $\bd_w u_1=d_{01}u_1$. Thus
$$
 \im Q_{s+1}=\ker\big(H_s(\calf_{-g})\longrightarrow H_s(\calf_{1-g})\big).
$$
Thus $\rk Q_{s+1}$ is the dimension of the subspace of $T_s$
consisting of classes that die in $\calf_{1-g}$. To find such classes it suffices to work with
smaller subcomplexes $V$ and $W$ of the $w$-based complex satisfying
\begin{equation}\label{eq:sandwich}
 V\subseteq \calf_{-g},\qquad V\subseteq W\subseteq \calf_{1-g},
 \qquad H(V)\xrightarrow{\ \cong\ } H(\calf_{-g})
\end{equation}
where the isomorphism is induced by inclusion. Let
$t_s=\dim T_s$ and $a_s=\rk(H_s(V)\to H_s(W))$.
We use primes for the corresponding quantities for $(-S^3,K)$.

\begin{lemma}\label{lem:kernel}
Under \eqref{eq:sandwich}, $\rk Q_{s+1}\ge t_s-a_s$.
If \eqref{eq:sandwich} also holds for $(-S^3,K)$, then
$\rk P_s\ge t_s-a'_{-s-r}$.
\end{lemma}
\begin{proof}
The inclusions give a commutative diagram
$$
\begin{array}{ccc}
 H_s(V) &\longrightarrow & H_s(W)\\
 \big\downarrow\rlap{$\,\scriptstyle\cong$} && \big\downarrow\\
 H_s(\calf_{-g}) &\longrightarrow & H_s(\calf_{1-g}).
\end{array}
$$
The left vertical map is an isomorphism by \eqref{eq:sandwich}.
It maps the kernel of the top row injectively into the kernel of
the bottom row, which is $\im Q_{s+1}$. Hence
$\rk Q_{s+1}\ge \dim H_s(V)-a_s=t_s-a_s$.

Applying the same argument to $(-S^3,K)$ in grading $s'$ and
using Lemma~\ref{lem:prime}, we have
$\rk P_s=\rk Q'_{s'+1}\ge t_s-a'_{s'}$.
\end{proof}

Combining Lemmas~\ref{lem:upper} and~\ref{lem:kernel}, we obtain
$$
 2t_s-a_s-a'_{-s-r}\le \rk P_s+\rk Q_{s+1}\le \dim N_{s+1}.
$$
Thus, to prove $\dim T_s\le\dim N_{s+1}$, it suffices to construct
subcomplexes satisfying \eqref{eq:sandwich} for both orientations
and to show that
\begin{equation}\label{eq:target}
                      a_s+a'_{-s-r}\le t_s.
\end{equation}

In Section~\ref{sec:bottom} we construct $V$ and $W$ for each
orientation using the diagram of Section~\ref{sec:page}.
In Section~\ref{sec:common} we put the two inclusions on the same singly pointed diagram,
where they take the form $I$ and $L\dual$. We can then compare
$\im L_*$ with $\ker I_*$ by means of the isomorphism $D_*$
of Proposition~\ref{prop:factor}.

\section{Two subcomplexes of the knot filtration}\label{sec:bottom}

Let $r=2g$. By Lemma~\ref{lem:occupancy}, a generator $\bmx$
belongs to $\calf_{-g}$ if and only if it has $r$ coordinates on
$F$. We define $V$ by requiring that these coordinates be
$c_1,\ldots,c_r$. To define $W$ we require only $c_2,\ldots,c_r$.
We show that $V$ and $W$ satisfy \eqref{eq:sandwich}.

\subsection{The local multiplicities}
Let $p$ be an intersection of an $\alpha$ circle and a $\beta$
circle. Choose oriented coordinates $(u,v)$ near $p$ so that
$\alpha$ is given by $v=0$ and $\beta$ by $v=b(u)$. We call
the two sectors between the graphs the \emph{inner sectors} and
the other two the \emph{outer sectors}.

For a domain from $\bmx$ to $\bmy$, let $n_L,n_R$ denote the
multiplicities in the left and right inner sectors, and $n_U,n_D$
those in the upper and lower outer sectors. Suppose first that
$b'(u)>0$ at $p$. With the order $(\bmbeta,\bmalpha)$ we have
\begin{equation}\label{eq:corner}
 n_L+n_R-n_U-n_D=\ind{p}{\bmy}-\ind{p}{\bmx}
\end{equation}
where $\ind{p}{\bmx}$ is $1$ if $p\in\bmx$ and $0$ otherwise.
Indeed, the $\beta$ part of the boundary runs from $\bmx$ to
$\bmy$. On each half of the $\beta$ strand at $p$, its coefficient
is the difference of the two adjacent multiplicities. Taking the boundary of this one-chain at $p$
gives \eqref{eq:corner}. If $b'(u)<0$ at $p$, the right hand
side of \eqref{eq:corner} changes sign.

\begin{center}
\includegraphics[width=304.03bp]{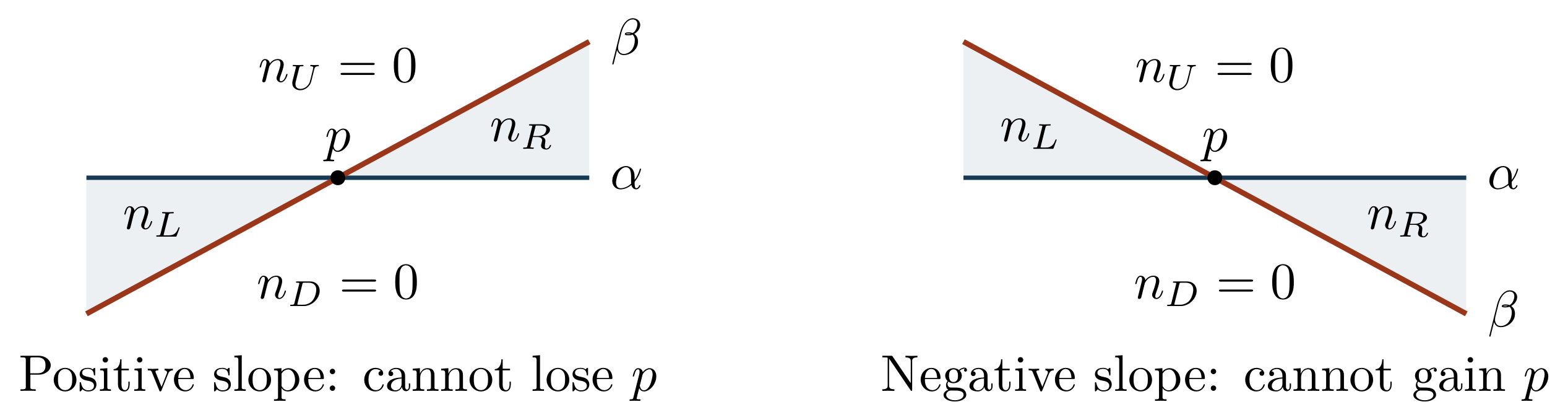}
\end{center}
Suppose both outer sectors belong to the region containing $w$.
For a disk counted by $\bd_w$, we have $n_U=n_D=n_w=0$.
Moreover, $n_L,n_R\ge 0$ by positivity of intersections, using
nearly symmetric data with a test point in each region
\cite[Definition~3.1 and Lemma~3.2]{OS17}. Thus if the slope is
positive, \eqref{eq:corner} gives
$\ind{p}{\bmy}\ge\ind{p}{\bmx}$. In particular, $p\in\bmx$
implies $p\in\bmy$. If the slope is negative, $p\in\bmy$ implies
$p\in\bmx$.

Consider the strip containing $a_i$ and $b_i$ in Section~\ref{sec:page}.
With the orientation $du\wedge dv$, the positive boundary
directions at its left and right ends are $-\bd_v$ and $\bd_v$,
respectively. Thus the positive pushoff $b_i$ has positive slope
at $c_i$. Both outer sectors at $c_i$ are joined to $w$ through
the cut disk by paths disjoint from the collar and the attaching
circles.

In the pointed complex $(\CF(S^3;\kk),\bd_w)$, put
\begin{equation}\label{eq:VW}
 \begin{split}
 V&=\langle\bmx\mid c_1,\ldots,c_r\in\bmx\rangle,\\
 W&=\langle\bmx\mid c_2,\ldots,c_r\in\bmx\rangle .
 \end{split}
\end{equation}
If $c_i\in\bmx$, then $c_i\in\bmy$ for every $\bmy$ occurring
in $\bd_w\bmx$. Hence $V$ and $W$ are subcomplexes. A generator of
$V$ has $r$ coordinates on $F$. A generator of $W$ has at least
$r-1$, even when one of its coordinates is an intersection of a
new circle with an old circle on $C$. By Lemma~\ref{lem:occupancy},
$$
 V\subseteq\calf_{-g},\qquad V\subseteq W\subseteq\calf_{1-g}.
$$
To verify \eqref{eq:sandwich}, it remains to show that the inclusion
$V\incl\calf_{-g}$ induces an isomorphism on homology.

\subsection{A filtration on the chain complex}
Every generator of $\calf_{-g}$ outside $V$ contains a crossing
introduced by the sweep in Section~\ref{subsec:sweep}. To cancel
these generators in pairs we use the rectangles in
Figure~\ref{fig:cells}. We give weight zero to these rectangles
and weight one to the remaining regions. The following lemma
allows us to count the disks supported on the rectangles by
passing to the associated graded complex.

We call a domain \emph{normalized} if its multiplicity at $w$ is zero.

\begin{lemma}\label{lem:potential}
Assign integers $\lambda_R$ to the regions $R$ of a singly pointed
diagram of $S^3$. There is an integer function $h_\lambda$ on tuples
such that for every normalized domain $E$ from $\bmx$ to $\bmy$,
\begin{equation}\label{eq:potential}
 h_\lambda(\bmy)-h_\lambda(\bmx)=\sum_R\lambda_R n_R(E).
\end{equation}
For nonnegative weights the spans of tuples with $h_\lambda\ge p$
give a finite decreasing filtration of the hat complex. Its graded
differential counts only domains supported in regions of weight zero.
\end{lemma}

\begin{proof}
Fix a generator $\bmx_0$. Since all generators represent the same
$\mathrm{Spin}^c$ structure on $S^3$, for each $\bmx$ there is a
domain from $\bmx_0$ to $\bmx$. Subtracting a multiple of $\Sigma$,
we obtain a normalized domain $E_\bmx$. Two such domains differ by
a normalized periodic domain, which is zero since
$H_2(S^3;\bbz)=0$ \cite[Section~2]{OS17}. Thus $E_\bmx$ is unique.
Define
$$
 h_\lambda(\bmx)=\sum_R\lambda_R n_R(E_\bmx).
$$
Let $E$ be a normalized domain from $\bmx$ to $\bmy$.
Then $E_\bmx+E$ is a normalized domain from $\bmx_0$ to $\bmy$.
By uniqueness, $E_\bmx+E=E_\bmy$, which gives \eqref{eq:potential}.

Suppose $\lambda_R\ge 0$ for every $R$. If $E$ is the domain of
a disk counted by the differential, then $n_R(E)\ge 0$ for all
$R$. Hence $h_\lambda(\bmy)\ge h_\lambda(\bmx)$. Equality holds
precisely when $n_R(E)=0$ for every $R$ with $\lambda_R>0$.
These are exactly the disks counted by the differential on the
associated graded complex. There are only finitely many generators,
so the filtration is finite. The filtration indices are integers
even when $\kk$ has positive characteristic.
\end{proof}

We will use the following lemma for the rectangles in
Figure~\ref{fig:cells} and for the bigons in Section~\ref{sec:weights}.

\begin{lemma}\label{lem:cell}
Suppose an elementary region is an embedded bigon or rectangle
with convex corners and no basepoint. Suppose its corners give
the change of coordinates of two tuples and their unchanged
coordinates miss its closure. The domain consisting of this region
with coefficient one has index one and signed count $\pm1$ for
suitable regular data. One can arrange these counts simultaneously
for any finite collection of such regions on a diagram.
\end{lemma}

\begin{proof}
Let $E$ be the given region. By the index formula
\cite[Corollary~4.10]{L1310}, with corrected proof in
\cite[Section~1]{L725}, the Maslov index of $E$ is $1/2+2/4=1$
for a bigon and $0+4/4=1$ for a rectangle. We follow
\cite[Theorem~3.4]{SW1} to compute the signed count.

First use the symmetric-product complex structure. In the
branched-cover description of a holomorphic disk
\cite[Lemma~3.6]{OS17}, the moving part projects to $\Sigma$ with
degree one over $E$ and zero elsewhere. It therefore maps
biholomorphically onto $E$. The constant coordinates lie outside
the closure of $E$ and split off near the image.

Consider the other projection, from $E$ to the Whitney strip.
For a bigon the projection has degree one and is unique up to
translation. For a rectangle the projection has degree two.
Compactify the strip to a disk with two marked boundary points.
The covering involution of the rectangle interchanges its opposite
corners. Such a conformal automorphism exists since this permutation
of the four corners preserves their cross-ratio. It is unique
since the images of three boundary points determine an automorphism
of the disk. The quotient is a disk with the two required marked
points, and its identification with the compactified strip is
unique up to translation. Thus in either case the moduli space
modulo translation consists of one point.

For the moving coordinates we apply the boundary injectivity
argument of \cite[Proposition~3.9]{OS17}. Each circle of the first
attaching system corresponding to a moving coordinate contains
an edge of $E$. The interior of $E$ misses these circles, and the
projection to each such edge is one-to-one. Thus small generic
variations of the curves give transversality. For each constant
coordinate the two circles meet transversely, so the linearized
operator is invertible. See also \cite[Section~13]{L1310}. For a
finite collection of regions we may make the perturbations
simultaneously and pull them back by an isotopy preserving the
incidences of the curves.

The unique regular point persists for sufficiently close generic
nearly symmetric data. To see that there are no other points,
consider a limiting disk. Its domain is the single region $E$
with coefficient one. It cannot split into two nonzero domains
with nonnegative integral multiplicities. A component with zero
domain is constant, and a nonconstant sphere or boundary bubble
would have positive multiplicity at the basepoint. Compactness
therefore excludes additional points. The coherent orientations
assign the unique point a sign, so the signed count is $\pm1$.
\end{proof}

\subsection{The lowest Alexander grading}
\begin{prop}\label{prop:bottom}
The inclusion $V\incl\calf_{-g}$ induces an isomorphism on homology.
\end{prop}

\begin{proof}
We show that $\calf_{-g}/V$ is acyclic. Let $\bmx$ be a generator
of $\calf_{-g}$. By Lemma~\ref{lem:occupancy}, all $r$ new $\beta$
circles are matched with new $\alpha$ circles on $F$. The remaining
coordinates of $\bmx$ form a generator on the old circles.

Let $p_{ij}$ be the intersection of the $i$th $\alpha$ leg and the
$j$th $\beta$ leg on $F$. By \eqref{eq:sweep}, the intersections
on $F$ are the $c_i$ and the $p_{ij}$ with $i<j$. In particular,
the two $\beta$ circles of the first block in \eqref{eq:word}
meet only the two $\alpha$ circles of this block on $F$. Thus
$\bmx$ matches these four circles among themselves. Removing
them and repeating the argument shows that each block is matched
within itself.

Fix one block and number its endpoints $1,2,3,4$. In this block
write $c_1,c_2$ for the distinguished crossings and $ij$ for
$p_{ij}$. The endpoints of the first arc are $1,3$ and those of
the second are $2,4$.

With rows indexed by the $\alpha$ circles and columns by the
$\beta$ circles, the matrix of intersections is
$$
 \begin{pmatrix}
  \{c_1,13\}&\{12,14,34\}\\
  \{23\}&\{c_2,24\}
 \end{pmatrix}.
$$
The two coordinates of $\bmx$ in the block give one point in
each row and each column. We call such a pair a \emph{state}.
There are four diagonal states and three off-diagonal states.
Every generator of $V$ has state $(c_1,c_2)$ in this block. Each
of the other three diagonal states is paired with an off-diagonal
state by one of the rectangles in Figure~\ref{fig:cells}.

\begin{figure}[htbp]
\centering
\includegraphics[width=\linewidth]{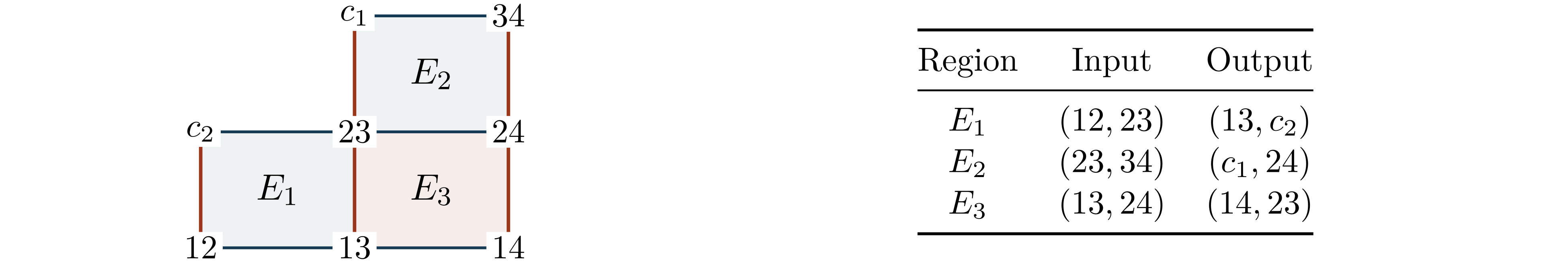}
\caption{The three elementary rectangles of one block, straightened
topologically. To the right one travels out along $\alpha$, and
upward one travels in along $\beta$. Thus the positive boundary in
this drawing is clockwise.}\label{fig:cells}
\end{figure}

We verify that $E_1,E_2,E_3$ are elementary regions. Going towards
the seam along the $i$th $\alpha$ leg, we meet the $\beta$ legs
in the order $i+1,i+2,\ldots$ by \eqref{eq:sweep}. Along the
$j$th $\beta$ leg we meet the $\alpha$ legs in the order
$j-1,j-2,\ldots$. In particular, the sides of $E_3$ join
consecutive intersections in the collar.

Starting at $c_2$ and going towards the second endpoint, we first
meet $12$ on the $\beta$ strand and $23$ on the $\alpha$ strand.
The other two sides of $E_1$ join these points to $13$. Its
$\beta$ boundary runs from $12$ to $c_2$ and from $23$ to $13$.
Thus $E_1$ is a domain from $(12,23)$ to $(13,c_2)$. Similarly,
starting at $c_1$ and going towards the third endpoint, we obtain
$E_2$ with the other three corners $23,34,24$. The strips between
the paired strands are empty. The strands of the other blocks
introduce no further intersections along any of these sides, and
neither basepoint lies in the rectangles.

Apply Lemma~\ref{lem:potential} with weight zero on $E_1,E_2,E_3$
in each block and weight one elsewhere. Let $\delta$ denote the
differential on the associated graded complex of $\calf_{-g}$.
We claim that $\delta$ counts precisely the individual rectangles
in Figure~\ref{fig:cells}.

Let $E$ be the domain of a disk counted by $\delta$. It is supported
on the chosen rectangles. In each block, $12$, $34$ and $14$ are
corners of only $E_1$, $E_2$ and $E_3$, respectively. Applying
\eqref{eq:corner} at these points, we see that each rectangle has
coefficient zero or one in $E$. At most one rectangle in a block
can have coefficient one. Indeed, the other possibilities are
excluded as follows.
\begin{itemize}
\item At $23$ the sum $E_1+E_2$ occupies opposite quadrants.
The alternating sum has absolute value two, contrary to
\eqref{eq:corner}.
\item For $E_1+E_3$ the target would contain $c_2$ and $14$ on
the same $\beta$ circle. For $E_2+E_3$ it would contain $c_1$ and
$14$ on the same $\alpha$ circle.
\item For $E_1+E_2+E_3$ the alternating sum is nonzero at six
corners, including the reentrant corner at $23$. The source and
target have only four coordinates between them in this block.
\end{itemize}
Rectangles in distinct blocks have disjoint closures and change
different coordinates. Thus a sum of $k$ such rectangles is a
concatenation of $k$ domains of Maslov index one. Since $E$ has
index one, it consists of a single rectangle. Conversely, each
rectangle contributes with coefficient $\pm1$ by Lemma~\ref{lem:cell}.
This proves the claim.

We now fix the coordinates on the old circles. For $g=1$, passing
to the quotient $\calf_{-g}/V$ removes the state $(c_1,c_2)$.
The associated graded complex of the quotient is the direct sum
of three acyclic complexes, one for each row of the table in
Figure~\ref{fig:cells}.

For arbitrary $g$, in each block either fix the state $(c_1,c_2)$
or choose one row of the table and allow both states in that row.
Since $\delta$ changes a single state along the corresponding
rectangle, each such choice gives a direct summand. The choice
of $(c_1,c_2)$ in every block gives precisely the generators of
$V$. Thus in the quotient every remaining summand has at least
one block with two states.

Fix such a summand and consider its first block with two states.
List the generators with the input state first and those with
the output state second. In this order, the matrix of $\delta$
and the relation obtained from $\delta^2=0$ are
$$
 \delta=\begin{pmatrix}\delta_0&0\\ U&\delta_1\end{pmatrix},
 \qquad \delta_1U+U\delta_0=0 .
$$
Here $\delta_0$ and $\delta_1$ count rectangles in the other
blocks, and $U$ counts the rectangle in the chosen block. Pair
the generators which agree in all other blocks. With respect to
this pairing, $U$ is diagonal with entries $\pm1$. Thus $U$ is
invertible and we have
$$
 h=\begin{pmatrix}0&U^{-1}\\0&0\end{pmatrix},\qquad
 \delta h+h\delta=\begin{pmatrix}1&0\\0&1\end{pmatrix}.
$$
Each summand is therefore contractible for any coherent choice of
signs. Since the filtration is finite, $\calf_{-g}/V$ is acyclic.
It follows that inclusion induces $H(V)\cong H(\calf_{-g})$.
\end{proof}

This proves \eqref{eq:sandwich}. The same construction applied to
$(-S^3,K)$ gives the second inclusion in Lemma~\ref{lem:kernel}.

\section{Comparing the two orientations}\label{sec:common}

Let $V\subseteq W$ and $V'\subseteq W'$ be the pairs constructed
in Section~\ref{sec:bottom} for $(S^3,K)$ and $(-S^3,K)$,
respectively. To compare the ranks $a_s$ and $a'_{-s-r}$ in
\eqref{eq:target}, we realize both pairs on the same singly
pointed Heegaard diagram.

Recall that we used $z$ in Lemma~\ref{lem:occupancy} to compute
the Alexander grading. The generators of $V$ and $W$ are specified
by the crossings in \eqref{eq:VW}, and their differentials count
all disks of Maslov index one with $n_w=0$, regardless of $n_z$.
We may therefore forget $z$. The same holds for $V'$ and $W'$.

Keeping $w$ fixed and interchanging the two attaching systems
replaces the pointed complex by its dual. Under this identification
an inclusion in one orientation is dual to a projection in the
other. Ozsv\'ath and Szab\'o \cite[Lemma~3.3]{OS13} use this
duality for the knot filtration to prove $\tau(\overline K)=-\tau(K)$.
Hedden \cite[Propositions~2.6 and~2.8]{H2051} gives the corresponding
description for knots in a three-manifold $Y$.

In each of our diagrams the distinguished crossings come from
positive pushoffs on $F$. Interchanging the attaching systems
reverses the sign of each crossing. Thus we need two sets of
crossings on the common diagram. We choose the diagrams so that,
after undoing the sweeps of Section~\ref{subsec:sweep}, the
crossings $c_i$ for $(S^3,K)$ and $d_i$ for $(-S^3,K)$ bound an
elementary bigon for each $i$. Lemma~\ref{lem:continuation} shows
that undoing the sweeps preserves both inclusion ranks.

\subsection{The two Heegaard diagrams}\label{subsec:tabs}
Fix the orientation of $\Sigma$. We call the diagram for $(S^3,K)$
the first diagram and that for $(-S^3,K)$ the second. In describing
both diagrams we use the labels of the first. Thus the circles
labeled $\alpha$ are the $\beta$ circles in the second diagram,
and conversely. As in Lemma~\ref{lem:closed}, we interchange the two compressed
copies of $S$ with their given identifications. Thus the old circles
and the lifts outside a collar of $\bd C$ are the same in both diagrams.

Consider the strip about $a_i$ on $F$. At each end extend the strip
into a small rectangle in $C$, which we call a \emph{tab}. Choose
the tabs pairwise disjoint and disjoint from the old circles.
Leave a narrower collar along the seam for the return of the
$\beta$ legs in the sweep.

\begin{figure}[htbp]
\centering
\includegraphics[width=344.31bp]{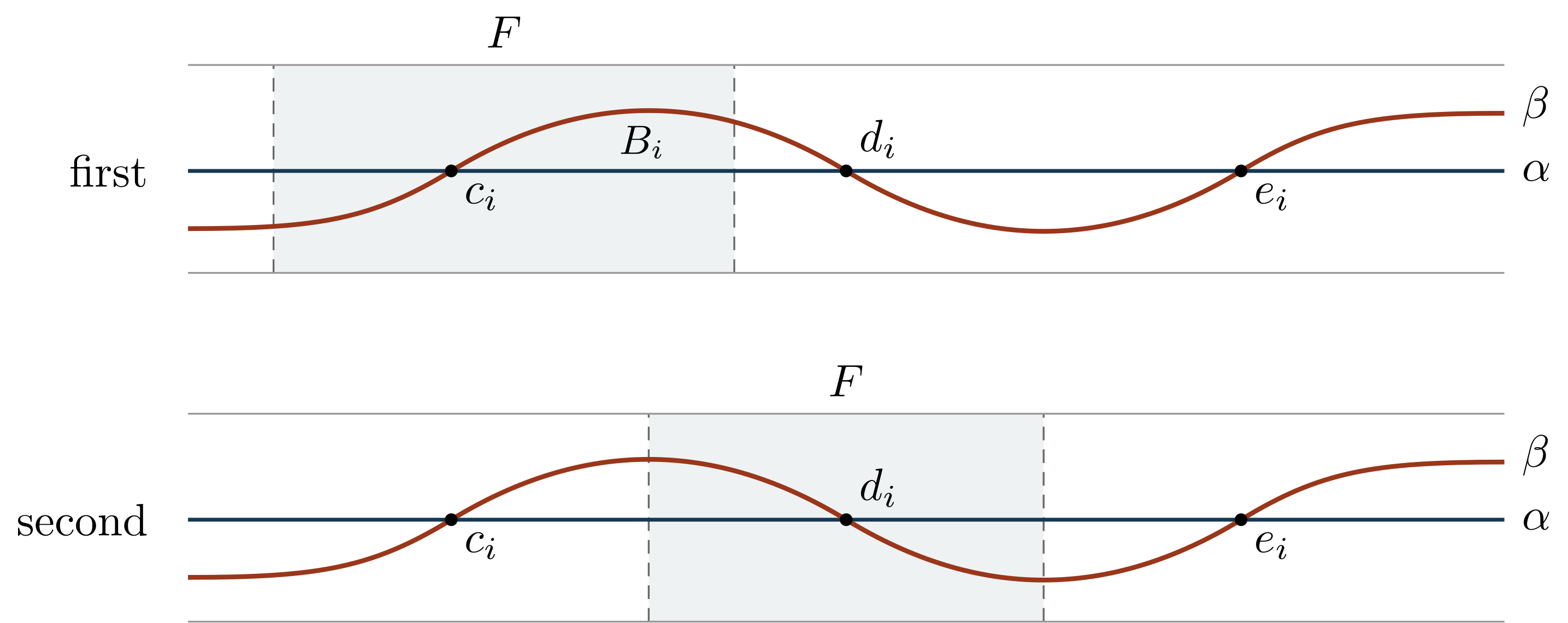}
\caption{The two choices of the page $F$ in an extended strip.
The dashed lines indicate the seam. The labels on the right are
those of the first diagram. The distinguished intersection is $c_i$
in the first diagram and $d_i$ in the second.}
\label{fig:two}
\end{figure}

Before the sweep we arrange that the two strands in the extended
strip meet in three points $c_i,d_i,e_i$, in this order. The
height of the $\beta$ strand relative to the $\alpha$ strand has
three simple zeros, with derivative signs $+,-,+$, respectively.
Figure~\ref{fig:two} shows the two positions of the seam.

At each end of the extended strip the order of the two strands
is prescribed by the positive pushoff in the first diagram.
\begin{enumerate}[label=(\roman*)]
\item In the first diagram the crossing on $F$ is $c_i$. Introduce
a cancelling pair of crossings $d_i,e_i$ in the right tab. This
leaves the order at both ends unchanged.
\item In the second diagram the crossing on $F$ is $d_i$. Since
the attaching systems are interchanged, the positive pushoff in
this diagram has negative slope in the coordinates of the first.
The order of the two strands at each end of the page is therefore
reversed. Introduce $c_i$ in the left tab and $e_i$ in the right
tab to restore the prescribed order.
\end{enumerate}
Each tab contains one strand of each attaching system. After
compression the change in the arcs amounts to moving their endpoints
in disjoint intervals of the boundary. Thus no boundary twist is
introduced. We perform the sweep in each diagram using its own
$\beta$ circles. The additional crossings in the tabs lie on $C$
outside the collar used for the sweep, so the proof of
Proposition~\ref{prop:bottom} applies to both diagrams.

Forget $z$ and undo the sweep in each diagram. In each extended
strip the two pairs of strands now have the same endpoints. Their
crossings also occur in the same order and with the same signs.
We show that a diffeomorphism of the strip fixed on its boundary
takes one pair to the other.

First reparametrize the longitudinal coordinate, keeping the ends
fixed, so that the three crossings have the same longitudinal
coordinates in both diagrams.

Let $b_1$ and $b_2$ denote the relative height functions in the
two diagrams. Since their zeros are simple and the
derivatives at corresponding zeros have the same sign, the quotient
$b_2/b_1$ extends to a smooth positive function. Thus linear
interpolation of the heights of the strands preserves the signs
and the simple zeros of their difference.

Near the strands this interpolation is realized by a vertical
vector field affine in the vertical coordinate. Its slope is the
difference of the vertical velocities divided by the difference of
the heights. The quotient extends smoothly across each crossing
by the same simple zero calculation. We cut off the vector field
near the sides of the strip and make the initial reparametrization
away from the sides as well. The strips are disjoint, so the
resulting diffeomorphisms give a diffeomorphism of $\Sigma$ fixing
$w$. It may move the seam.

We have thus identified the two singly pointed diagrams up to the
order of the attaching systems. At each of $c_i,d_i,e_i$ we can
join the two outer sectors to $w$ along the sides of the strip and
through the cut disk. In the first diagram the slope is positive
at $c_i$ and negative at $d_i$. Thus if $\bmy$ occurs in $\bd\bmx$,
\eqref{eq:corner} gives
$$
 c_i\in\bmx\ \Longrightarrow\ c_i\in\bmy,\qquad
 d_i\in\bmy\ \Longrightarrow\ d_i\in\bmx .
$$
In the second diagram the slope at $d_i$ is positive, so
$d_i\in\bmx$ implies $d_i\in\bmy$. Let $B_i$ denote the
elementary bigon bounded by the two strands between $d_i$ and
$c_i$. With the order of the first diagram it runs from $d_i$
to $c_i$.

\subsection{Invariance of the inclusion maps}\label{subsec:continuation}
The sweep fixes a neighborhood of each distinguished crossing on
$F$. We use this fact to show that the continuation maps and the
homotopies for the two compositions preserve the subcomplexes
defined by these crossings.

\begin{lemma}\label{lem:continuation}
In either construction undoing the sweep gives a chain homotopy
equivalence of pairs
$$
           (W,V)_{\rm swept}\ \simeq\ (W,V)_{\rm unswept}.
$$
The complexes in each pair require the same distinguished page
crossings, with the first one optional in $W$. The equivalence
preserves the absolute Maslov grading.
\end{lemma}

\begin{proof}
Fix either diagram with its own order of the attaching systems.
We use the moving-boundary maps of
\cite[Theorem~7.3, equations (16)--(17)]{OS17} for $b_1=0$ and the
changes of almost complex structure of \cite[Theorem~6.1]{OS17}.
Let $p$ be a distinguished crossing. It suffices to show that
if a strip from $\bmx$ to $\bmy$ contributes to a continuation
map or a homotopy, then $p\in\bmx$ implies $p\in\bmy$.

Choose a point in each of the four sectors of a small neighborhood
of $p$. Cutting $F$ along the strips gives a disk containing $w$.
Thus each of the two outer points can be joined to $w$ by a path
in $F$ disjoint from the attaching circles. We make these choices
for all the distinguished crossings, keeping the neighborhoods
and paths disjoint from the collar in which the sweep takes place.

Choose the isotopy to be generic away from these neighborhoods
and paths. Between two consecutive tangencies the attaching
circles remain transverse. On each such interval we carry the
diagram by a surface isotopy fixing the chosen neighborhoods and
paths, and then change the almost complex structure.

At a tangency a pair of intersections is created or cancelled.
Up to transverse isotopies before and after the tangency, the
creation of a pair is given by an exact Hamiltonian isotopy in
a small disk. Indeed, choose local area coordinates in which the
moving strand is horizontal. Displace it normally to create the
two intersections. On the same strand, away from the other curve,
make a displacement in the opposite direction so that the total
integral of the displacement is zero. A primitive of the displacement,
cut off in the normal direction, gives the local Hamiltonian up
to sign. The displacement can be chosen arbitrarily small at the
tangency. The reverse isotopy cancels the pair.

Let $n$ be the genus of $\Sigma$. For $q=w$ and for each of the
chosen sector points $q$, we require the divisor
$$\mathcal D_q=\{q\}\times\Sym^{n-1}(\Sigma)\ \subset\ \Sym^n(\Sigma)$$
to be complex for the nearly symmetric data, as in
\cite[Definition~3.1 and Lemma~3.2]{OS17}. In the construction
for $b_1=0$ just before equation (16) of \cite{OS17}, the point
$w$ alone suffices during the isotopy. The additional points
chosen here are all fixed. We do not need a test point in a
region swept out by a moving strand.

We describe the homotopies for the two compositions, following
the proof of \cite[Theorem~7.3]{OS17}. For either composition,
insert a strip of length $R$ between the isotopy and its reverse.
On this strip the attaching circles and the almost complex data
are those of the intermediate diagram. For fixed endpoints,
consider the one-dimensional parametrized moduli space of strips
of index zero with $n_w=0$. By compactness and gluing, its ends
at $R=\infty$ correspond to pairs of rigid continuation strips
with the same intermediate generator. Their signed count gives
the corresponding coefficient of the composite. At $R=0$
we obtain the continuation map for the concatenated isotopy.

Next follow the isotopy up to time $t$ and retrace it, using a
smooth reparametrization which is constant near the turning point.
As $t$ decreases from $1$ to $0$, this contracts the concatenated
isotopy to the stationary one. At $t=1$ we use the data chosen
at $R=0$, and at $t=0$ we use the translation-invariant data of
the initial diagram. Only constant strips contribute to the latter
map, which is the identity.

All the boundary tori in these two families occur in the original
isotopy. Their union is compact and misses the diagonal and all
the divisors $\mathcal D_q$. We keep these divisors complex
throughout, fix the data on the strip ends and make the choices
relative to the prescribed data at the ends of the parameter
intervals. For large $R$ we use the data obtained by gluing the
two continuation problems.

We explain why these restrictions allow the usual transversality
argument of \cite[Theorem~3.4]{OS17}. Near the boundary tori we
can vary the almost complex structure away from the diagonal
and the divisors. For a nonconstant strip we can localize a
domain-dependent variation near an interior point in this
neighborhood where the derivative is nonzero. Such points exist
by unique continuation.

We choose the local move at a tangency to be supported away
from the other intersections. Thus at each intersection which
persists as a constant strip, the tangent spaces of the two tori
are fixed and transverse. For translation-invariant data the
linearized operator at the constant strip is invertible. We take
the data there sufficiently close to this model, so invertibility
persists. We connect these choices to the data for the ordinary
differentials by fixed-boundary continuation. Subdividing the
path of data into sufficiently short intervals, we use the same
argument on each interval.

In each family the remaining ends of the one-dimensional moduli
spaces arise from breaking off a differential strip at either
end. Thus counting the parametrized strips of index $-1$ with
$n_w=0$ gives the two successive chain homotopies. It remains to
show that these homotopies, as well as the continuation maps,
preserve the required crossings.

Let $u$ be a strip from $\bmx$ to $\bmy$ counted by one of the
maps or homotopies. Its intersection number with each
$\mathcal D_q$ is nonnegative by positivity of intersections.
Moving an outer sector point $q$ along its path to $w$ gives a
homotopy from $\mathcal D_q$ to $\mathcal D_w$ disjoint from the
boundary tori and the limiting tuples. The intersection number
with $u$ is constant along this homotopy. Since $n_w(u)=0$, we
have $n_U(u)=n_D(u)=0$.

We verify \eqref{eq:corner} for $u$ at $p$. Both attaching circles
are fixed near $p$. Take a short transversal to the $\beta$ strand
on each side of $p$, with endpoints in the adjacent sectors. The
change in the intersection number along each transversal equals
the signed number of passages of the $\beta$ boundary of $u$
across it.

Indeed, intersect $u$ with the family of point divisors along
the transversal. The boundary of the resulting one-chain at the
two ends of the family gives the difference of the intersection
numbers. Its boundary on the torus counts the passages across the
transversal. We may compute this count after a small transverse
perturbation of the boundary path relative to its ends.

Subtracting the two changes gives the coefficient of $p$ in the
boundary of the $\beta$ part of $u$. Since the distinguished
crossing $p$ has positive slope in the chosen diagram, we have
$$
 0\le n_L+n_R=n_L+n_R-n_U-n_D
    =\ind{p}{\bmy}-\ind{p}{\bmx}.
$$
It follows that $p\in\bmx$ implies $p\in\bmy$. We have used
only the behavior of the strip near $p$ and the vanishing of
the outer multiplicities. In particular, the argument is
independent of the index of $u$. Thus the continuation maps in
both directions, the homotopies for both compositions and the
fixed-boundary changes of data all restrict to $V$ and $W$.
For each continuation map the two restrictions commute with the
inclusions $V\incl W$.

The continuation maps preserve the relative Maslov grading.
Since they induce isomorphisms on $\HF(S^3;\kk)$, which is
supported in degree zero, their absolute grading shift is zero.
The same holds for their restrictions.
\end{proof}

\subsection{The two inclusions on the common diagram}
Let $(X,\bd)$ denote the hat complex of the common singly pointed
diagram with the order $(\bmbeta,\bmalpha)$ of the first diagram.
Choose the regular data of Lemma~\ref{lem:cell} for the bigons
$B_i$. By Lemma~\ref{lem:continuation}, changing the data preserves
the inclusion ranks. For the opposite order we use the reversed
data, so that the corresponding complex is $X\dual$.

Let $J\subseteq\{1,\ldots,r\}$. If $\bmx$ contains $c_i$ for
every $i\in J$, then each generator in $\bd\bmx$ contains all
these $c_i$. Thus the generators containing the specified $c_i$
span a subcomplex of $X$.

For the $d_i$ the implication is reversed. If $\bmx$ misses some
$d_i$ with $i\in J$, then every generator in $\bd\bmx$ misses
the same $d_i$. Dividing out the subcomplex spanned by these
generators gives a quotient with basis the images of the generators
containing $d_i$ for all $i\in J$. We use the following notation
for $J=\{1,\ldots,r\}$ and $J=\{2,\ldots,r\}$.
\begin{center}
\begin{tabular}{@{}lll@{}}
\toprule
 & Subcomplex of $X$ & Quotient of $X$\\
\midrule
All $r$ required & $V_c:\ c_1,\ldots,c_r$ & $V_d:\ d_1,\ldots,d_r$\\
First optional & $W_c:\ c_2,\ldots,c_r$ & $W_d:\ d_2,\ldots,d_r$\\
\bottomrule
\end{tabular}
\end{center}
Requiring $c_1$ in addition to $c_2,\ldots,c_r$ gives the
subcomplex $V_c$ of $W_c$. Dividing $W_d$ by the span of the
generators missing $d_1$ gives $V_d$. Denote the inclusion and
the projection by
\begin{equation}\label{eq:IL}
 I\colon V_c\incl W_c,\qquad L\colon W_d\onto V_d .
\end{equation}
By Lemma~\ref{lem:continuation}, $I$ represents the inclusion
for $(S^3,K)$, so $\rk H_s(I)=a_s$. For $(-S^3,K)$ we work in
$X\dual$. The dual of $V_d$ is the annihilator of the kernel of
$X\onto V_d$. It is therefore spanned by the duals of the
generators containing $d_1,\ldots,d_r$. Similarly, $W_d\dual$
is spanned by the duals of the generators containing
$d_2,\ldots,d_r$. Thus the inclusion for $(-S^3,K)$ is
$L\dual\colon V_d\dual\incl W_d\dual$.

Since $(X\dual)_j=(X_{-j})^*$, the map $H_{-s-r}(L\dual)$ is
the transpose of $H_{s+r}(L)$. Applying
Proposition~\ref{prop:bottom} and Lemma~\ref{lem:continuation},
we obtain
\begin{equation}\label{eq:ranks}
 t_s=\dim H_s(V_c),\qquad
 a_s=\rk H_s(I),\qquad a'_{-s-r}=\rk H_{s+r}(L).
\end{equation}
In this comparison we have kept $w$ fixed and interchanged the
attaching systems. In Lemma~\ref{lem:prime} we also interchanged
$w$ and $z$ to compare the two first differentials.

\section{Proof of the main theorem}\label{sec:weights}

In this section, we prove Theorem \ref{thm:main} and corollaries in the introduction section.

Let $I\colon V_c\incl W_c$ and $L\colon W_d\onto V_d$ be the maps
in \eqref{eq:IL}. By \eqref{eq:ranks}, the inequality
$a_s+a'_{-s-r}\le t_s$ is equivalent to
$\dim\im H_{s+r}(L)\le\dim\ker H_s(I)$. The image is a subspace
of $H_{s+r}(V_d)$ and the kernel is a subspace of $H_s(V_c)$.

Recall that $d_i$ and $c_i$ are the two corners of the bigon
$B_i$. Replacing $d_i$ by $c_i$ for every $i$ and keeping the
coordinates on the old circles fixed gives a bijection between
the generators of $V_d$ and $V_c$. We use these bigons to construct
an isomorphism $H_{s+r}(V_d)\to H_s(V_c)$ taking the image of
$H_{s+r}(L)$ into the kernel of $H_s(I)$.

\begin{prop}\label{prop:factor}
For the maps in \eqref{eq:IL} there is a chain isomorphism
$D\colon V_d\longrightarrow V_c$ of degree $-r$ such that
$$
             W_d\xrightarrow{\,L\,} V_d\xrightarrow{\,D\,}
                    V_c\xrightarrow{\,I\,} W_c
$$
is chain nullhomotopic as a map from $W_d$ to $W_c$.
\end{prop}

In their calculation for the unlink, Baldwin and Levine
\cite[proofs of Propositions~4.2 and~4.3]{BL2750} use a map from
a quotient complex to a subcomplex. For the multiply pointed
unknot they compose basepoint actions given by counts of small
bigons. In our diagram a disk passing through $B_i$ can change
other coordinates besides replacing $d_i$ by $c_i$. We use a
filtration to show that only the elementary bigons contribute
to the diagonal entries of $D$.

The same product of maps will give the isomorphism $D$ and the
nullhomotopy of $IDL$. Since the first crossing is optional in
$W_d$ and $W_c$, we apply the map corresponding to $B_1$ last.
This allows us to define the homotopy on $W_d$ with values in $W_c$.

\begin{proof}
For $\phi\in\pi_2(\bmx,\bmy)$, let $\epsilon(\phi)$ be the signed
count of holomorphic representatives of $\phi$ modulo translation,
and let $n_{B_i}(\phi)$ be the multiplicity of $\phi$ in $B_i$.
For $1\le i\le r$, define $A_i\colon X\to X$ by
$$
 A_i\bmx=\sum_{\bmy}\ \sum_{\substack{\phi\in\pi_2(\bmx,\bmy)\\
                          \mu(\phi)=1,\ n_w(\phi)=0}}
           n_{B_i}(\phi)\,\epsilon(\phi)\,\bmy .
$$
Equivalently, multiply the contribution of $\phi$ to $\bd$ by
$t^{n_{B_i}(\phi)}$, differentiate with respect to $t$ and set
$t=1$. Compare the definition of the basepoint map $\Psi_z$ in
Zemke \cite[Section~3]{Z3114}. Here we use the multiplicity in
the region $B_i$ of the singly pointed diagram and keep $w$ as
the only basepoint.

Let $h_i$ be the function in Lemma~\ref{lem:potential} obtained by
giving weight one to $B_i$ and zero to every other region. Define
$R_i\colon X\to X$ by $R_i\bmx=h_i(\bmx)\bmx$. For each disk
$\phi$ from $\bmx$ to $\bmy$ counted by $\bd$, its contribution
to the coefficient of $\bmy$ in $(R_i\bd-\bd R_i)\bmx$ is
$(h_i(\bmy)-h_i(\bmx))\epsilon(\phi)=n_{B_i}(\phi)\epsilon(\phi)$.
It follows from this identity and $\bd^2=0$ that
\begin{equation}\label{eq:commute}
        A_i=R_i\bd-\bd R_i,\qquad \bd A_i+A_i\bd=0 .
\end{equation}
Hedden and Ni \cite[proof of Lemma~3.1]{HN803} use a similar diagonal
homotopy to compare the actions of homologous curves.

Let $\phi$ be a disk from $\bmx$ to $\bmy$ counted by $A_i$.
The region $B_i$ occupies one inner sector at each of its corners
$c_i$ and $d_i$. Since $n_{B_i}(\phi)>0$ and both outer
multiplicities at $c_i$ vanish, \eqref{eq:corner} gives
$$
 1\le n_{B_i}(\phi)\le n_L+n_R
   =\ind{c_i}{\bmy}-\ind{c_i}{\bmx}\le 1.
$$
Thus $n_{B_i}(\phi)=1$, $c_i\notin\bmx$ and $c_i\in\bmy$.
At $d_i$ the slope is negative, so the same calculation gives
$d_i\in\bmx$ and $d_i\notin\bmy$. Hence every disk counted by
$A_i$ replaces $d_i$ by $c_i$.

Consider $A_1\cdots A_r$, where $A_r$ acts first. For example,
when $g=1$, let $\mathbf u$ denote the coordinates on the old
circles. The elementary bigons $B_2$ and $B_1$ give the term
$$
 (\mathbf u,d_1,d_2)\xrightarrow{\ A_2\ }(\mathbf u,d_1,c_2)
      \xrightarrow{\ A_1\ }(\mathbf u,c_1,c_2).
$$
The intermediate generator contains $c_2$, so it belongs to $W_c$
before we apply $A_1$.

In general, put $B=A_2\cdots A_r$. Consider a sequence of disks
contributing to $B$ and fix $i\ge 2$. The disk counted by $A_i$
has $d_i$ in its source and $c_i$ in its target. By
\eqref{eq:corner}, none of the preceding disks can introduce $d_i$
and none of the subsequent disks can remove $c_i$. Thus the initial
generator contains $d_2,\ldots,d_r$, and the final generator
contains $c_2,\ldots,c_r$.

It follows that $B$ vanishes on the kernel of the projection
$X\onto W_d$ and has image in $W_c$. Hence it induces a map
$$
 \overline B\colon W_d\longrightarrow W_c.
$$
We use $\bd$ also for the induced differentials on $W_d$ and $W_c$.
Since each $A_i$ anticommutes with $\bd$ by \eqref{eq:commute}
and $r-1=2g-1$ is odd, we have
$\bd\overline B=-\overline B\bd$.

The map $A_1$ preserves $W_c$ since no disk counted by $A_1$ can
remove any of $c_2,\ldots,c_r$. Also $R_1$ sends each generator
to a scalar multiple of itself, so $R_1$ preserves $W_c$. Put
$T=A_1\overline B\colon W_d\to W_c$. We have
\begin{equation}\label{eq:null}
       T=\bd H+H\bd,\qquad H=-R_1\overline B\colon W_d\longrightarrow W_c.
\end{equation}
Indeed,
$$
 \bd H+H\bd=-\bd R_1\overline B-R_1\overline B\bd
           =(R_1\bd-\bd R_1)\overline B=T.
$$
Consider now the whole product $A_1\cdots A_r$. A disk counted
by $A_1$ requires $d_1$ in its source, and none of the preceding
disks can introduce $d_1$. Thus $T$ vanishes on the generators
of $W_d$ missing $d_1$, which span $\ker L$. Each generator
occurring in $T\bmx$ contains $c_1$ as well as $c_2,\ldots,c_r$, so
$\im T\subseteq V_c$. It follows that there is a unique map
$D\colon V_d\to V_c$ with $T=IDL$.

Since $\bd^2=0$, \eqref{eq:null} gives $\bd T=T\bd$.
Substituting $T=IDL$, we obtain
$I(\bd D-D\bd)L=0$. Since $I$ is injective and $L$ is surjective,
we have $\bd D=D\bd$. Each $A_i$ has degree $-1$, so $D$ has
degree $-r$.

To show that $D$ is an isomorphism, let $\mathbf u$ be a generator
on the old circles and put
$$
 \bmx_{\mathbf u}=(\mathbf u,d_1,\ldots,d_r),\qquad
 \bmy_{\mathbf u}=(\mathbf u,c_1,\ldots,c_r).
$$
As $\mathbf u$ varies, these give bases of $V_d$ and $V_c$,
respectively. Apply Lemma~\ref{lem:potential} with weight zero on
$B_1,\ldots,B_r$ and weight one elsewhere. Let $h$ denote the
resulting function. Replacing $d_i$ by $c_i$ along $B_i$ preserves
$h$. Thus $h(\bmx_{\mathbf u})=h(\bmy_{\mathbf u})$.

Suppose a sequence of disks contributing to $D\bmx_{\mathbf u}$
ends at $\bmy_{\mathbf v}$ with
$h(\bmy_{\mathbf v})=h(\bmx_{\mathbf u})$. Since $h$ cannot decrease
along any disk, each disk in the sequence preserves $h$. Hence
its domain is supported on the bigons $B_1,\ldots,B_r$.

The disk counted by $A_i$ contains $B_i$ with multiplicity one.
If a disk contains $B_j$, the corner calculation at $d_j$ shows
that it removes $d_j$. No subsequent disk can introduce $d_j$,
so no two disks in the sequence can contain $B_j$. Since there
are $r$ disks and $r$ bigons, the disk counted by $A_i$ has
domain exactly $B_i$. Thus the only sequence preserving $h$ is
$B_r,\ldots,B_1$. It ends at $\bmy_{\mathbf u}$, and each bigon
has signed count $\pm1$ by Lemma~\ref{lem:cell}. Consequently
$$
 D\bmx_{\mathbf u}=\pm\bmy_{\mathbf u}+
 \sum_{h(\bmy_{\mathbf v})>h(\bmy_{\mathbf u})}
       a_{\mathbf u\mathbf v}\,\bmy_{\mathbf v},
 \qquad a_{\mathbf u\mathbf v}\in\kk .
$$
Order the two bases by $h$, using the same order of the $\mathbf u$
for each fixed value of $h$. In these bases the matrix of $D$ is
triangular with diagonal entries $\pm1$. Thus $D$ is an isomorphism.
\end{proof}

\begin{proof}[Proof of Theorem~\ref{thm:main}]
By Proposition~\ref{prop:bottom}, the pairs constructed for
$(S^3,K)$ and $(-S^3,K)$ satisfy \eqref{eq:sandwich}.
By Proposition~\ref{prop:factor}, $D$ induces an isomorphism
$H_{s+r}(V_d)\to H_s(V_c)$ and $IDL$ induces the zero map.
Thus
$$
 D_*\big(\im H_{s+r}(L)\big)\ \subseteq\
 \ker\big(H_s(I)\colon H_s(V_c)\longrightarrow H_s(W_c)\big).
$$
By \eqref{eq:ranks}, the image of $H_{s+r}(L)$ has dimension
$a'_{-s-r}$ and the kernel of $H_s(I)$ has dimension $t_s-a_s$.
Since $D_*$ is injective, $a'_{-s-r}\le t_s-a_s$. Equivalently,
$$
 a_s+a'_{-s-r}
     =\rk H_s(I)+\rk H_{s+r}(L)
     \le \dim H_s(V_c)=t_s .
$$
This proves \eqref{eq:target}. Applying Lemmas~\ref{lem:kernel}
and~\ref{lem:upper}, we obtain
\begin{equation}\label{eq:both-ranks}
 t_s\le 2t_s-a_s-a'_{-s-r}
     \le \rk P_s+\rk Q_{s+1}\le \dim N_{s+1}.
\end{equation}
By conjugation symmetry the bidegrees $(s,-g)$ and $(s+1,1-g)$
correspond to $(s+2g,g)$ and $(s+2g-1,g-1)$, respectively.
Taking $m=s+2g$ gives \eqref{eq:main}.
\end{proof}

\begin{proof}[Proof of Corollary~\ref{cor:hom}]
We work over $\mathbb F=\mathbb F_2$. We first show that
\begin{equation}\label{eq:hom-rank}
 m_1(K)=\rk\big(d_{10}\colon \HFK(K;\mathbb F)\to\HFK(K;\mathbb F)\big).
\end{equation}
Here we take the rank over all Alexander and Maslov gradings.

Let $C^-$ be the free $\mathbb F[U]$-module generated by the tuples
$\bmx$ of our doubly pointed diagram. We use the convention that
$U$ lowers the Alexander grading by one. Thus we count disks with
$n_z=0$ and weight each disk by $U^{n_w}$, as in
\cite[Section~2]{Z3111}. In the notation of
Section~\ref{sec:arrows}, the differential is
$$
 \bd^-=\sum_{a\ge 0}U^a d_{a0}
       =d_{00}+U d_{10}+U^2d_{20}+\cdots .
$$
Put $M=H(C^-,\bd^-)=\HFKm(K;\mathbb F)$. Reducing modulo $U$
gives the complex $\widehat C=C^-/UC^-$ with differential $d_{00}$,
so $H(\widehat C)=\HFK(K;\mathbb F)$.

Suppressing the grading shifts, the short exact sequence
$$
 0\longrightarrow C^-\xrightarrow{\ U\ } C^-
   \xrightarrow{\ \pi\ }\widehat C\longrightarrow 0
$$
gives an exact sequence
$$
 M\xrightarrow{\ U\ }M\xrightarrow{\ \pi_*\ }\HFK(K;\mathbb F)
 \xrightarrow{\ \delta\ } M\xrightarrow{\ U\ } M .
$$
We claim that $\pi_*\delta=d_{10}$. Indeed, let $x$ be a
$d_{00}$-cycle in $\widehat C$. Lift $x$ to $C^-$ using the same
linear combination of tuples with coefficients in $\mathbb F$.
Since $d_{00}x=0$, we have
$$
 \bd^-x=U(d_{10}x+Ud_{20}x+\cdots).
$$
Since $(\bd^-)^2=0$ and multiplication by $U$ is injective on
$C^-$, the element $\bd^-x/U$ is a cycle. By the definition of
the connecting homomorphism, it represents $\delta[x]$. Reducing
this cycle modulo $U$ gives $d_{10}x$, as claimed.

By exactness, $\im\delta=\ker U$ and $\ker\pi_*=UM$. Hence
$$
 \im d_{10}=\pi_*(\ker U)\cong
 \frac{\ker U}{\ker U\cap UM}.
$$
We compute this quotient on each summand of $M$. The module $M$
is finitely generated over the principal ideal domain $\mathbb F[U]$.
Multiplication by $U$ is injective on the free summands and on
the primary summands for irreducible polynomials other than $U$.
On a summand $\mathbb F[U]/(U^n)$ generated by $y$, the kernel of
$U$ is spanned by $U^{n-1}y$. For $n>1$ this element belongs to $UM$,
whereas for $n=1$ the class of $y$ contributes one dimension to the
quotient. This proves \eqref{eq:hom-rank}.

It remains to bound the rank of $d_{10}$. Write
$H_a=\HFK(K,a;\mathbb F)$, summing over the Maslov gradings.
By \eqref{eq:maps}, the direct sums of $P_s$ and $Q_{s+1}$ over
$s$ are the restrictions of $d_{10}$ to $H_{-g}$ and of $d_{01}$
to $H_{1-g}$, respectively. Thus \eqref{eq:both-ranks} gives
$$
 \dim H_{-g}\le
 \rk(d_{10}\colon H_{-g}\to H_{1-g})
 +\rk(d_{01}\colon H_{1-g}\to H_{-g}).
$$
By the filtered chain homotopy equivalence interchanging $i$ and
$j$ in $\calc$ \cite[Proposition~3.9 and the discussion preceding
Proposition~3.10]{OS24}, the $j$-filtration on $\calc\{i=0\}$
corresponds to the $i$-filtration on $\calc\{j=0\}$. On the first
slice the filtration index is $A$, and on the second it is $-A$.
Thus the induced isomorphism on the $E^1$ pages takes $H_a$ to
$H_{-a}$ and intertwines the first differentials. In particular,
$$
 \rk(d_{01}\colon H_{1-g}\to H_{-g})
 =\rk(d_{10}\colon H_{g-1}\to H_g).
$$
Since $g\ge 1$, the images of the two restrictions of $d_{10}$
lie in distinct Alexander gradings $1-g$ and $g$. Their sum is
therefore direct. It follows that
$$
 \dim H_g=\dim H_{-g}
 \le \rk(d_{10}\colon H_{-g}\to H_{1-g})
    +\rk(d_{10}\colon H_{g-1}\to H_g)
 \le \rk d_{10}=m_1(K).
$$
Since the top term is nonzero by genus detection
\cite[Theorem~1.2]{OS22}, this proves $m_1(K)\ge 1$.
\end{proof}

\begin{proof}[Proof of Corollary \ref{cor:prime}]
Write $K=K_1\#\cdots\#K_r$, where $K_i$ is a prime knot of
Seifert genus $g_i$. Then $g=g_1+\cdots+g_r$. We suppress the
coefficient field $\kk$.

Since $\HFK(K_i,a)=0$ for $a>g_i$, the connected sum formula
\cite[Theorem~7.1]{OS24} gives
$$
 \HFK_m(K,g)\cong
 \bigoplus_{m_1+\cdots+m_r=m}
 \bigotimes_{i=1}^r \HFK_{m_i}(K_i,g_i).
$$
Now choose a subset $J\subseteq\{1,\ldots,r\}$ of cardinality $j$.
For each $i\in J$ take the next-to-top term of $K_i$, and for
each $i\notin J$ take the top term. More precisely, put
$\epsilon_i=1$ if $i\in J$ and $\epsilon_i=0$ otherwise.
Since $\sum_i\epsilon_i=j$, the connected sum formula gives
a direct summand $V_J$ of $\HFK_{m-j}(K,g-j)$ given by
$$
 V_J=
 \bigoplus_{m_1+\cdots+m_r=m}
 \bigotimes_{i=1}^r
 \HFK_{m_i-\epsilon_i}(K_i,g_i-\epsilon_i).
$$

For each $i\in J$, Theorem~\ref{thm:main} gives
$$
 \dim_{\kk}\HFK_{m_i-1}(K_i,g_i-1)
 \ge \dim_{\kk}\HFK_{m_i}(K_i,g_i).
$$
Multiplying the dimensions of the factors and summing over
$m_1+\cdots+m_r=m$, we obtain
$\dim_{\kk}V_J\ge\dim_{\kk}\HFK_m(K,g)$.

Distinct subsets $J$ give distinct tuples of Alexander gradings
$(g_1-\epsilon_1,\ldots,g_r-\epsilon_r)$ in the connected sum
formula. Hence the sum of the $V_J$ is direct, and
$$
 \dim_{\kk}\HFK_{m-j}(K,g-j)
 \ge \sum_{|J|=j}\dim_{\kk}V_J
 \ge \sum_{|J|=j}\dim_{\kk}\HFK_m(K,g).
$$
There are $\binom{r}{j}$ subsets of cardinality $j$, which proves
the inequality.
\end{proof}

Write $J\le K$ if there is a ribbon concordance from $J$ to $K$.
Let $K_{p,q}$ denote the $(p,q)$-cable of $K$, where $p$ is the
longitudinal winding number and $\gcd(p,q)=1$. Hom and Park
\cite[Conjecture~1.1]{HP3115} conjectured that for $p>1$ every
nontrivial knot $J$ with $J\le K_{p,q}$ is itself a $(p,q)$-cable.

\begin{cor}\label{cor:ribbon}
Let $K\subset S^3$ be a knot and let $p>1$. If $J\le K_{p,q}$
and $J$ is nontrivial, then $J$ is prime. In particular,
$K_{p,q}$ cannot be obtained by a band sum of two nontrivial
knots forming a split link.
\end{cor}

\begin{proof}
We follow the proof of \cite[Theorem~1.3]{HP3115}. Recall that
$h_{\min}(J)$ is the minimum height of a homologically inessential
component of the immersed curve invariant of $J$, with value zero
if there is no such component \cite[Section~2]{HP3115}.

Suppose that $J=J_1\#J_2$, where both summands are nontrivial.
By Corollary~\ref{cor:hom}, each $\HFKm(J_i;\mathbb F_2)$ has
an $\mathbb F_2$-summand over $\mathbb F_2[U]$. Thus
\cite[Proposition~3.1]{HP3115} gives $h_{\min}(J)=2$.
This also removes the fiberedness hypothesis from
\cite[Theorem~1.6]{HP3115}.

Since $J\le K_{p,q}$, the immersed curve invariant of $K_{p,q}$
also has a homologically inessential component, and hence so does
that of $K$ by the cabling formula, as in the proof of
\cite[Theorem~1.3]{HP3115}. By \cite[Remark~2.1 and
Propositions~2.3 and~2.5]{HP3115},
$$
 2=h_{\min}(J)\ge h_{\min}(K_{p,q})
   =p\,h_{\min}(K)-p+1\ge p+1>2,
$$
a contradiction.

Finally, if $K_{p,q}$ were a band sum of a split link
$J_1\sqcup J_2$ with both components nontrivial, Miyazaki's
theorem \cite{M2451} would give $J_1\#J_2\le K_{p,q}$,
contradicting the first assertion.
\end{proof}

\end{document}